\documentclass[a4paper,centertags,oneside,11pt]{amsart}
\usepackage{mathrsfs}
\usepackage{appendix}
\usepackage{amssymb}
\usepackage{fancyhdr}
\usepackage{charter}
\usepackage{typearea}
\usepackage{pdfsync}
\usepackage{color}
\usepackage[colorlinks,linkcolor=blue,anchorcolor=blue,citecolor=green]{hyperref}
\usepackage{mathrsfs}
\usepackage[a4paper,top=2.8cm,bottom=3cm,
            left=2.7cm,right=2.7cm]{geometry}

\usepackage{enumitem}
\usepackage{color}
\setlist[1]{itemsep=5pt}
\newcommand{\comment}[1]{}

\makeatletter
      \def\@setcopyright{}
      \def\serieslogo@{}
      \makeatother

\newcommand{\CC}{\mathbb C}

\newcommand{\ov}{\overline}

\allowdisplaybreaks[2]
\def\O{\Omega}

\def\-{\overline}

\def\ov{\overline}

\def\CC{{\mathbb C}}

\def\ov{\overline}

\def\O{\Omega}

\newtheorem{theorem}{Theorem}
\newtheorem{lemma}[theorem]{Lemma}
\newtheorem{corollary}[theorem]{Corollary}

\newtheorem{question}[theorem]{Question}

\newcommand{\C}{\mathbb C}

\newcommand{\tr}{\operatorname{tr}}
\newcommand{\adj}{\operatorname{adj}}
\newcommand{\Rea}{\operatorname{Re}}
\newcommand{\Ima}{\operatorname{Im}}
\newcommand{\bL}{\overline L}
\newcommand{\bD}{\overline D}
\newcommand{\eps}{\varepsilon}
\newcommand{\rr}{\mathfrak r}
\newcommand{\poly}{N^{O(1)}}
\newcommand{\dd}{\mathrm d}
\newcommand{\HH}{\mathcal H}
\numberwithin{equation}{section}
\newcommand{\B}{\mathbb B}
\begin{document}

\title{$H$-Extendible Points and  the
Cheng--Yau Conjecture}
\author{Chin-Yu Hsiao}
\address{Department of Mathematics, National Taiwan University}
\email{chinyuhsiao@ntu.edu.tw}
\thanks{Chin-Yu Hsiao is partially supported by National Science and Technology Council project 113-2115-M-002-011-MY3.}
\author{Xiaojun Huang}
\address{Department of Mathematics, Rutgers University, New Brunswick, NJ 08903, USA.}
\email{huangx@math.rutgers.edu}
\thanks{Xiaojun Huang is partially supported  by NSF DMS-2247151}

\author{Xiaoshan Li}
\address{School of Mathematics and Statistics, Wuhan University, Wuhan, Hubei 430072, China.}
\email{xiaoshanli@whu.edu.cn}
\thanks{Xiaoshan Li is supported in part by NSFC (12361131577, 12271411)}
\author{Guokuan Shao}
\address{School of Mathematics (Zhuhai), Sun Yat-sen University, Zhuhai, Guangdong 519082, China.}

\email{shaogk@mail.sysu.edu.cn}

\maketitle

\begin{abstract}
With essential  assistance  of  ChatGPT 6.1, we reduce the Cheng--Yau conjecture for smoothly bounded
pseudoconvex domains to the $h$-extendible case already established by Hsiao, Huang and Li almost a year ago with pure human effort. More precisely, we show that if every
strongly pseudoconvex boundary point of a smoothly bounded
pseudoconvex domain $\Omega\subset\mathbb C^{n+1}$ is locally spherical
and its Bergman invariant function is uniformly greater than that of
$\Delta\times\mathbb B^n$, 
then the weakly pseudoconvex locus, if nonempty,
contains a point of Levi corank one and finite regular
type. Such a point is $h$-extendible in the sense of Yu.
The proof exploits the developing map in the spirit of the Mir-Zaitsev theory as carried out in  our previous paper by the first three authors  and a comparison of
Bergman kernels at a single point.
When the Bergman metric is K\"ahler--Einstein, both hypotheses
are satisfied. Indeed, the Bergman invariant is constant and is identically
equal to that of $\mathbb B^{n+1}$, which is strictly greater than that
of $\Delta\times\mathbb B^n$. Combining this result with the earlier results of Hsiao--Huang--Li and Huang--Xiao, we conclude that a
smoothly bounded pseudoconvex domain has a K\"ahler--Einstein
Bergman metric if and only if it is biholomorphic to the unit
ball of the same dimension, thereby resolving a longstanding
conjecture of Cheng and Yau.
\end{abstract}

\section{Introduction }\label{intro}

\subsection{Main results and the respective contributions
of the authors and AI}\label{sec:main-results}
The classical Cheng--Yau conjecture asks whether
the Bergman metric of a smoothly bounded pseudoconvex domain
is K\"ahler--Einstein if and only if the domain is
biholomorphic to the unit ball of the same dimension.

In a paper written about a year ago, Hsiao, Huang and Li~\cite{HHL26}
proved that if a smooth pseudoconvex domain, possibly unbounded,
admits a weakly pseudoconvex $h$-extendible boundary point \cite{Yu93}, then its Bergman metric, which is always well defined at least outside
a proper complex analytic subvariety of the domain, cannot be
Einstein.  Thus, to settle the Cheng--Yau conjecture, it suffices to show
that, for a smoothly bounded pseudoconvex domain with a
K\"ahler--Einstein Bergman metric, the weakly pseudoconvex
locus, if nonempty, contains an $h$-extendible point. 
Hsiao, Huang and Li~\cite{HHL26} further showed that if a possibly
unbounded pseudoconvex domain with real-analytic boundary of
finite-type is not strongly pseudoconvex and has a
K\"ahler--Einstein Bergman metric, then its boundary must
contain a weakly pseudoconvex $h$-extendible point. When domains are bounded, these in particular  establish the Cheng-Yau conjecture for
bounded pseudoconvex domains with real-analytic boundary.

The mathematical results described above were obtained
entirely through human effort, without any assistance of AI.
In light of the work of Hsiao, Huang and Li, the pursuit of
a solution to the Cheng--Yau conjecture in its full generality
naturally leads to the following problem interacting the boundary CR geometry and the interior Bergman geometry.

\begin{question}\label{h-extendible-question}
Let $D\subset\C^{n+1}$ be a possibly unbounded smooth
pseudoconvex domain that is not strongly pseudoconvex.
Suppose that its Bergman metric is well defined outside a
possibly empty complex hypersurface in $D$.  Under what  geometric  assumption on   its Bergman metric   must $\partial D$
contain a weakly pseudoconvex $h$-extendible point?
\end{question}

The main theorem of this paper is as follows:
\begin{theorem}
\label{h-extendible-theorem}
Let $\Omega\Subset\C^{n+1}$ with $n\ge1$ be a smoothly bounded
pseudoconvex domain that is not strongly pseudoconvex.
Suppose that the Bergman metric of $\Omega$ is
K\"ahler--Einstein. Then $\partial\Omega$ contains a weakly
pseudoconvex $h$-extendable point.
\end{theorem}

In fact, we shall prove a slightly stronger version (Theorem \ref{reduction} to be stated in the next section) of
Theorem~\ref{h-extendible-theorem}. The boundedness assumption
on $\Omega$, however, is essential, as the example in  \cite{HHL26-2} demonstrates.

Combining   Theorem~\ref{h-extendible-theorem} with the  following earlier
result of Hsiao--Huang--Li~\cite{HHL26},
we immediately obtain  Corollary \ref{cor:main}.

\begin{theorem}[\textnormal{Hsiao-Huang-Li} \cite{HHL26}]
\label{thm:hhl-obstruction}
Let $\Omega\subset \C^{n+1}$ with $n\ge1$ be a smoothly  
pseudoconvex domain (possibly unbounded)  that is not strongly pseudoconvex.
Suppose that the Bergman metric of $\Omega$ is
K\"ahler--Einstein. Then $\partial\Omega$ can not contain any  weakly
pseudoconvex $h$-extendible point.
\end{theorem}

\begin{corollary}
\label{cor:main}
Let $\Omega\Subset\C^{n+1}$, $n\ge1$, be a bounded pseudoconvex
domain with $C^\infty$ boundary. If its Bergman metric is
K\"ahler--Einstein, then $\partial\Omega$ is strongly
pseudoconvex and $\Omega$ is biholomorphic to $\B^{n+1}$.
\end{corollary}

\medskip
\noindent
\textbf{Comparison of the present paper with the authors'
previous work \cite{HHL26}.}
The present paper builds on the analytic and geometric
foundations established by the first three authors in
\cite{HHL26}. In that paper, the authors established a
localization theorem for the Bergman kernel on possibly
unbounded pseudoconvex domains near boundary points of
finite D'Angelo type, thereby resolving a longstanding
question left open by Engli\v{s}. This result, combined
with a new scaling argument at an $h$-extendible boundary
point (motivated by the paper of Boas-Straube-Yu \cite{BSY95}), led to the proof of Theorem 3  stated above.
The authors then proceeded to establish the existence of
weakly pseudoconvex $h$-extendible points in the
real-analytic setting. The corresponding result in the
smooth finite-type setting was subsequently established
in Appendix~II of \cite{HHL26}.

The principal objective of the present paper is to
establish such an existence result without any finite-type
assumption for smoothly bounded pseudoconvex domains
with K\"ahler--Einstein Bergman metrics. In fact,
Theorem~5 below establishes a stronger result under
weaker geometric hypotheses. (But the boundedness is still crucial).
Although Corollary 4 includes the bounded real-analytic case settled in [HHL26], its proof depends on that work at two distinct stages. Under the Kähler–Einstein hypothesis, Theorem 2.9 and Lemma 3.2 of [HHL26] give the hypotheses of Theorem 5. 
If the weakly pseudoconvex locus were nonempty,
Theorem~5 and Lemma~6 would yield a weakly pseudoconvex
$h$-extendible point, whose existence is ruled out by
\cite[Theorem~1.4]{HHL26}.  Thus the domain is strongly pseudoconvex, and the result of Huang and Xiao [HX21] completes the proof.  
 {\bf  The fundamental mathematical contributions of the two papers are substantially distinct and complementary.}
In particular,  the obstruction stated in
Theorem 3  applies even to unbounded domains. By contrast, the boundedness assumption is essential for Theorem~2
of the present paper \cite{HHL26-2}.

\medskip
\noindent\textbf{A more detailed account of the respective
contributions of AI and the human authors}:
In the summer of 2026, the authors of~\cite{HHL26} invited G. Shao
to join them in pursuing a solution to the Cheng--Yau conjecture in the smooth category.
Encouraged by the rapidly growing capabilities of AI in tackling
difficult mathematical problems, X. Li and G. Shao engaged in
extensive exchanges with ChatGPT since September 2026, drawing on ideas and approaches suggested by the first  two  authors. 

With fundamental assistance from AI, Hsiao, Huang, Li and Shao  
showed that if the strongly pseudoconvex points of
$M:=\partial D$ are locally spherical and $M$ contains a weakly
pseudoconvex point of finite D'Angelo type, then $M$ contains
a weakly pseudoconvex $h$-extendible point.
Subsequently, through an argument developed primarily by the 
authors themselves, Hsiao, Huang, Li and Shao showed that, for a smoothly bounded pseudoconvex domain, under the
assumption that the scalar curvature
 of the Bergman
metric is bounded from below, every boundary point of finite
regular type is necessarily of finite D'Angelo type.
Combined with the earlier results of~\cite{HHL26} and~\cite{HX}, these
two results yield an affirmative answer to the Cheng--Yau
conjecture for smoothly bounded pseudoconvex domains whose
boundaries are of finite regular type.

We note that, in the unbounded case, even the completeness
and the K\"ahler--Einstein property of the Bergman metric do
not guarantee the existence of a single boundary point of
finite-type. Indeed, there exists an unbounded domain
$D\subset\CC^3$ whose Bergman metric is complete and
K\"ahler--Einstein and whose real-analytic boundary
$M=\partial D$ is of infinite regular contact type at every
point \cite{HHL26-2}.

Through extensive exchanges between  X. Li-G. Shao and the AI  for more than two month by now,
a preliminary paper with essential  help from  ChatGPT was drafted  to give a solution to Question~\ref{h-extendible-question}
in the case where $D$ is bounded. As a consequence, this
provides a solution to the Cheng--Yau conjecture in its full generality.

The   senior authors supplied crucial mathematical ideas that helped the last two authors to guide
ChatGPT~6.1 in developing the framework of the proof. 
Our underlying geometric intuition was that the
K\"ahler--Einstein condition on the Bergman metric of
a smoothly bounded pseudoconvex domain should prevent
its boundary from being too flat. We therefore expected
that the weakly pseudoconvex locus, if nonempty, should
contain an $h$-extendible point, thereby reducing the problem
to the earlier work of Hsiao, Huang and Li \cite{HHL26}.

We describe here one  key communication with AI that played a fundamental role:
The relevant results of \cite{HHL26} apply even to
unbounded pseudoconvex domains of finite D'Angelo type. The extension theorem of
Mir-Zaitsev \cite{MZ21} played an essential role in \cite{HHL26}  to establish a suitable
smooth extension theorem for the developing map and thus give a contradiction of non-existence of an $h$-extendable but not strongly pseudoconvex point.
In this paper,  we restrict ourselves to smoothly
bounded pseudoconvex domains, as the conclusion may fail
in the unbounded case when points of infinite-type are
allowed \cite{HHL26-2}. This restriction, however, gives us a considerable
geometric advantage. In particular, it enables us to
circumvent the formidable difficulty of extending the
developing map smoothly to a full boundary neighborhood
of a weakly pseudoconvex point of possibly infinite-type.
The underlying geometric idea is quite simple. The
compactness of the weakly pseudoconvex locus, when
nonempty, allows us to select a geometrically favorable
point. Roughly speaking, we start with a weakly
pseudoconvex point farthest from a fixed interior point
of the domain. A small perturbation of the supporting
function, if necessary, yields a nearby weakly
pseudoconvex point lying at the edge of a simply
connected spherical cap. Consequently, the developing
map is automatically single-valued on this cap, thereby
circumventing the delicate monodromy problem.
Through  the aid of the Levi determinant estimate and other CR analysis, we expected to prove that the developing map extends smoothly up to the edge of the cap from a suitable one-sided region.
We expected that this weaker form of boundary regularity
would suffice to rule out the possibility that the weakly
pseudoconvex locus is nonempty but contains no
$h$-extendible point.
  Thus the ideas underlying the Mir-Zaitsev extension theory
\cite{MZ21} were  instrumental in guiding our
investigations and shaping our approach to the problem.
With these ideas in mind, we achieved our first key
breakthrough after extensive exchanges between the
human authors and ChatGPT 6.1.

The authors also  simplified the original proof
substantially that was obtained with essential assistance from
ChatGPT~6.1, and rewrote it to make it more accessible to
the mathematical community. These simplifications, which
required several  new ideas from us, reduced the length of the higher-dimensional part of the original proof by nearly half and made the overall argument considerably more transparent.
Three of the new ideas that emerged in the course of
simplifying the proof deserve particular mention: 
First, in Section~7, we bound the Levi determinant from
below by a power of the second smallest Levi eigenvalue.
Second, in Section~8.2, we control the reciprocal of the
Jacobian $J$ of the developing map by estimating a
holomorphic primitive of $J^{-\alpha}$ for a suitably
small $\alpha>0$. Finally, in Section~8.4, by preserving
a critical point under holomorphic approximation, we
obtain the desired contradiction by a direct application
of Rouch\'e's theorem. We also made use of the solution of Bloom's conjecture by the second author with his coauthors
in \cite{HY21,CHYY26} to  simplify the proof.
\bigskip

Yau further conjectured in \cite{Yau82} that every bounded pseudoconvex
domain whose Bergman metric is complete and K\"ahler--Einstein
is biholomorphic to a bounded homogeneous domain.
In this connection, we mention a recent preprint by
O. Bakkacha~\cite{Ba26}, in which a counterexample to Yau's
conjecture was proposed. More precisely, the preprint presents
a bounded pseudoconvex domain in $\CC^4$ whose Bergman metric
is complete and K\"ahler--Einstein, but whose holomorphic
automorphism group fails to act transitively. In particular,
the domain is not homogeneous. We also observe that its
boundary contains no strongly pseudoconvex points.
According to the contributor, the construction and its proof
were generated by ChatGPT Astra 6.3. Although certain algebraic
computations have been formally verified in Lean, a complete
human verification of the argument remains to be carried out.

\subsection{History and more background discussions}

For a bounded domain $\Omega \subset \mathbb{C}^{n+1}$ with $n\ge 0$,  a fundamental invariant  quantity is its Bergman kernels and associated Bergman metric  that is  a K\"ahler metric  invariant under biholomorphic transformations. Bergman kernels and metrics
 reflect the function-theoretic and geometric properties of the domains. Cheng and Yau \cite{CY80} and Mok-Yau  established that every bounded pseudoconvex domain in $\mathbb{C}^{n+1}$  admits a unique complete K\"ahler-Einstein metric up to a scaling factor, which is also biholomorphically invariant.  The K\"ahler-Einstein metric reflects the pluri-potential and  geometric property of the domain and is  established by solving  a complex Monge-Amp\`ere equation.

 A natural  problem arising from these works is to determine under what circumstances the Bergman metric and the complete K\"ahler-Einstein metric coincide. 
  Yau \cite{Yau82} already asked in 1982 that the Bergman metric of a bounded pseudoconvex domain  is complete and Einstein  if and only if the domain is a homogeneous domain.
    Earlier, Cheng \cite{C79} had conjectured the Bergman metric of a smoothly bounded strongly pseudoconvex domain is K\"ahler-Einstein if and only if the domain is biholomorphic to the complex unit ball.  
   A  classical theorem of Wong \cite{W77} states that  a smoothly bounded homogeneous domain is biholomorphic to the ball. 
   Since the Bergman metric of a smoothly bounded pseudoconvex domain is complete \cite{Oh81}, combining conjectures of Cheng and Yau leads to the Cheng-Yau conjecture that  we mentioned in \S\ref{sec:main-results}, which is now answered by
   Corollary \ref{cor:main}.






The main difficulty in resolving the above Cheng-Yau conjecture lies in the fact that both metrics are defined in a highly abstract manner and, apart from the case of the basic models, are essentially impossible to compute explicitly.
The Cheng-Yau conjecture remained dormant for almost twenty years before a breakthrough by Fu and Wong in their  paper \cite{FW97}. Their paper first relates the  Fefferman localization  of the Bergman kernel to the Einstein property of the Bergman metric, 
which has influenced  subsequent studies.   Cheng's conjecture-also known as the Cheng-Yau conjecture for bounded strongly pseudoconvex domains---was proved in complex dimension two by Fu and Wong \cite{FW97} in the simply connected case and by Nemirovski and Shafikov \cite{NS06} in the general two diemsnional  case. Huang and Xiao \cite{HX} subsequently resolved the conjecture in all dimensions, building on the work of many earlier authors.
In a recent paper, Savale and Xiao \cite{SX25} established the conjecture for smoothly bounded pseudoconvex domains of finite-type in complex dimension two. An earlier result of Fu and Wong \cite{FW97} proved the same conclusion for smoothly bounded complete Reinhardt pseudoconvex domains of finite-type in \(\mathbb{C}^2\). For a more comprehensive historical account and further references, we refer the reader to the recent paper of the second and third authors with Scott James \cite{HJL25}. Yuan Yuan
solved the Cheng-Yau conjecture for bounded smooth Reinhardt domains.

Related variations of the Cheng-Yau conjecture have also been explored by S.~Li in \cite{Li05,Li09,Li16}, Gaussier-Zimmer \cite{GZ22} and in a recent paper by Yuan \cite{Yuan25}. There has also been extensive work on the Bergman geometry of bounded domains and more general complex manifolds. For a few representative references, we mention the celebrated work  of Mok  \cite{Mo89,Mo12} and the many references therein.

\section{Reduction to Levi Corank One and the Scaling Obstruction}

\subsection{Reduction to an $h$-extendable boundary point}\label{sec:reduction}

In what follows, we write $\Omega$ for the smoothly bounded
pseudoconvex domain under consideration and write $M=\partial\Omega$
for its boundary.
 We also write $M_+$ for the strongly pseudoconvex locus, the set of all strongly pseudoconvex points, and  $W=M\setminus M_+$ for the set of weakly pseudoconvex points, called the weak locus for brevity.  For a smoothly defining function $\rho$ of $\ov{\Omega}$, we write $\mathcal L_p$  for its Levi form at $p\in M$ acting on  $T^{1,0}_pM$, and  write
 $W_1=\{p\in W:\dim_\C\ker\mathcal L_p=1\}$.
For a domain $G$ let $K_G$ be its
diagonal Bergman kernel and write
\[
 g_G=i\partial\bar\partial\log K_G,\qquad
 J_G=\frac{\det g_G}{K_G},\qquad
 c_j=J_{\B^j}=\frac{(j+1)^j\pi^j}{j!}.
\]

The  paper is dedicated to proving the following theorem, which immediately gives Theorem \ref{h-extendible-theorem}:
\begin{theorem}\label{reduction}
Let $\Omega\Subset\C^{n+1}$, $n\ge1$, be a smoothly bounded 
pseudoconvex domain. Suppose $M_+$ is locally CR equivalent to the sphere of the same dimension  and
\begin{equation}\label{volgap}
                      \inf_\Omega J_\Omega>c_1c_n .
\end{equation}
If $W\ne\varnothing$, then there is a point $p\in W_1$ which is  finite regular
$1$-type point in $M$. In particular, $p$ is $h$-extendable.
\end{theorem}

\begin{proof}[Proof of Corollary \ref{cor:main} assuming Theorem~\ref{reduction}]
It is trivial that the point on $M$ which is furthest to a fixed interior point of $\O$ is strongly pseudoconvex. By Hsiao--Huang--Li
\cite[Theorem~2.9 and Lemma~3.2]{HHL26}, $M_+$ is locally spherical and
\begin{equation}\label{KE}
 J_\Omega\equiv c_{n+1},\qquad
 \frac{c_{n+1}}{c_1c_n}=\frac12\left(1+\frac1{n+1}\right)^{n+1}>1 .
\end{equation}
If $W$ were nonempty, Theorem~\ref{reduction} would give a weak
$h$-extendible point. This contradicts \cite[Theorem~1.4]{HHL26} which is  Theorem \ref{thm:hhl-obstruction} in $\S$ 1.1.
Thus, $M$ is strongly pseudoconvex and the theorem of Huang--Xiao
\cite[Theorem~1.1]{HX} shows that $\Omega$ is biholomorphic to the ball.
\end{proof}

\subsection{Regular contact finite-type point with Levi corank-1}

For a holomorphic curve germ $\gamma$
through $p\in M$ let $\nu(\gamma)$ denote  order of vanishing of $\gamma$  at $0$. Recall that the regular 1-type and D'Angelo 1-type (or simply, regular type or D'Angelo type) are defined by the following, respectively: 
\[
 \Delta_{\rm reg}(M,p)=\sup_{\nu(\gamma)=1}\nu(\rho\circ\gamma),
 \qquad \Delta_1(M,p)=\sup_{1\le\nu(\gamma)<\infty}
                       \frac{\nu(\rho\circ\gamma)}{\nu(\gamma)}.
\]
At a pseudoconvex point of finite D'Angelo type and Levi corank one,
the Catlin and D'Angelo multitypes agree, which is what is called a $h$-extendible point
\cite{Yu93}. The following result may well be known. For lack of a convenient reference, we include a short proof:

\begin{lemma}\label{average}
At every $p\in W_1$, one has $\Delta_1(M,p)=\Delta_{\rm reg}(M,p)$. Thus, any point $p\in W_1$ with finite regular contact type is an $h$-extendable point.
\end{lemma}
\begin{proof}
 Let $\gamma $ be a holomorphic curve with $\gamma(0)=p$. Let $\nu(\gamma)=m>0$ and
$\rho\circ\gamma=O(|\zeta|^k)$.  Since $\Delta_{\rm reg}(M,p)\ge 2$, we may assume that
$k>2m$. After a linear change of coordinates and reparametrization,
we may also assume that $\gamma_1(\zeta)=\zeta^m$.
Write
\[
 \gamma(\zeta)=\sigma(\zeta^m)+R(\zeta),
\]
where $\sigma$ is holomorphic near $0$ with $\sigma(0)=p$ and
$R$ consists of all terms whose degrees are not divisible
by $m$. We claim that $\nu(R)\ge k/2$. 
Otherwise, write $\gamma(\zeta)=\sum_{\ell\ge m}v_\ell\zeta^\ell$
and let $j<k/2$ be the smallest index such that
$v_j\ne0$ and $m\nmid j$. By the minimality of $j$,
all preceding nonzero terms of $\gamma$ have degrees
divisible by $m$. Comparing the coefficients of $\zeta^j$
and $|\zeta|^{2j}$ in $\rho\circ\gamma$, we see that
$ 
 \partial\rho(0)v_j=0,
 \mathcal L_0(v_j,\bar v_j)=0.$ 
By the   pseudoconvexity, we see  that
$v_j$ is in the one-dimensional
Levi kernel subspace. Similarly,  $\sigma'(0)$  is also in the Levi kernel subspace.
We thus reach  a contradiction as their first
components of these two vectors  are zero and one, respectively.

Now every term in the Taylor expansion of $\rho\circ\gamma$
of total degree less than $k$ involving $R$ or $\bar R$
is linear in these terms and hence has at least one
exponent not divisible by $m$. Therefore
$\rho\circ\sigma(\zeta^m)=O(|\zeta|^k)$.
Since $\sigma$ is regular, we obtain
$\Delta_{\rm reg}(M,p)\ge\nu(\rho\circ\sigma)\ge k/m$.
Thus, we see easily that $ 
\Delta_1(M,p)=\Delta_{\rm reg}(M,p). $
The last statement in the lemma  follows from \cite{Yu93}.
\end{proof}

\subsection{Volume comparison and  null directions}\label{product}

We will prove Theorem~\ref{reduction} by seeking a contradiction. Suppose that
\begin{equation}\label{infinite}
 W\ne\varnothing,\qquad
 \Delta_{\rm reg}(M,p)=\infty\quad\text{for every }p\in W_1 .
\end{equation}
This also includes the case $W_1=\varnothing$.


We now discuss the scaling procedure to be used in this paper, which   is designed to handle the very flat case, where the usual finite-type polynomial scaling is no longer effective.
Let $\Omega$ be the domain under consideration.
Let $\rho$ be a local defining function of $\Omega$.
We call $R$ a scaling limit of $\Omega$ if there exist
holomorphic embeddings
$\Psi_j:B(0,R_j)\to\C^{n+1}$, with $R_j\to\infty$,
and positive constants $\epsilon_j\to0$ such that
\[
 r_j:=\frac{1}{\epsilon_j}\Psi_j^*\rho
 \longrightarrow R
\]
locally uniformly on $\C^{n+1}$.
We just need   the following exponential model in our proof.

\begin{lemma}\label{obstruction}
Suppose that $\Omega$ admits the scaling limit
\begin{equation}\label{models}
 R(U,V,S)=\Rea S+|V|^2+e^{2\Rea U},\qquad
 (U,V,S)\in\C\times\C^{n-1}\times\C.
\end{equation}
Then
$ 
 \inf_\Omega J_\Omega\le c_1c_n.$ 
When $n=1$, the variable $V$ in (\ref{models}) is absent.
\end{lemma}

\begin{proof} 
We  apply  further dilation in the $U$-direction
to obtain a product domain in the limit. Since $r_j$
converges to $R$ locally uniformly, after passing to a
subsequence, we may assume that $R_j>j^2$ and
$\sup_{B(0,j^2)}|r_j-R|<\frac1j.$ 
Define a holomorphic embedding on $B(0,j)$ by
$ 
 \Xi_j(U,V,S)=\Psi_j(jU,V,S).
$ 
Then
\[
 D_j:=\Xi_j^{-1}(\Omega)
 =\{\Rea S+|V|^2+e^{2j\Rea U}+E_j<0\},
 \qquad |E_j|\le j^{-1}.
\]
Since $e^{2j\Rea U}$ tends to zero when $\Rea U<0$
and to infinity when $\Rea U>0$, we see that $D_j$
converges to the product domain
$ 
 \mathcal D=\{\Rea U<0\}\times\{\Rea S+|V|^2<0\}$ 
in the following sense: Every compact subset of
$\mathcal D$ is contained in $D_j$ for all sufficiently
large $j$, and every limit point of a bounded sequence
$p_j\in D_j$ belongs to $\overline{\mathcal D}$.

Write  $c=\inf_\Omega J_\Omega$.  We may assume that
$c>0$, since otherwise there is nothing to prove.
Let $o=(-1,0,-1)$ and define
$
 k_j=|\det\Xi'_j|^2 K_\Omega\circ\Xi_j.$ 
 $\mathcal D$ is exausted by the inverse images $G_t$ of
$t\Delta\times t\B^n$, $0<t<1$, under the product
Cayley transform sending $o$ to zero.
For a fixed $t$ and sufficiently large $j$, we have
$\overline{G_t}\subset D_j$. Since $K_{G_t}$ tends
to infinity at the boundary of $G_t$, the ratio
$k_j/K_{G_t}$ attains its maximum at an interior point.
At this point, comparing the complex Hessians of
the logarithms we obatin
\[
 c k_j\le (J_\Omega\circ\Xi_j)k_j
 =\det\partial\bar\partial\log k_j
 \le\det\partial\bar\partial\log K_{G_t}
 =c_1c_n K_{G_t}.
\]
Thus, $k_j/K_{G_t}\le c_1c_n/c$ throughout $G_t$.
Since $K_{G_t}(o)=t^{-2(n+1)}K_{\mathcal D}(o)$,
 letting $j\to\infty$ and then letting $t\rightarrow 1$, we see that
\begin{equation}\label{gap}
 \limsup_{j\to\infty}
 \frac{k_j(o)}{K_{\mathcal D}(o)}
 \le\frac{c_1c_n}{c}.
\end{equation}
We next use the extremal functions charaterization for the Bergman function as in \cite[\S3]{HHL26}. The normalized
kernel $k=K_{\mathcal D}(\cdot,o)/\sqrt{K_{\mathcal D}(o)}$
is a constant times $(1-U)^{-2}(1-S)^{-n-1}$ by the Cayley transform. For $A\gg1$ let
$s=-A^{-1}\log|(1-U)(1-S)|$. On $\overline{\mathcal D}$ we have
$s\le0$ and $s\to-\infty$ at infinity. Take $R=R(A)>0$ sufficiently large such that $s<-3$ on
$\overline{\mathcal D}\cap\{R-1\leq|X|\leq R\}$.
By the above convergence of $D_j$ to $\mathcal D$, for
sufficiently large $j$, $(1-U)(1-S)\neq0$ and $s\leq1$
on $D_j\cap B(0,R)$. Moreover, $s<-2$ on
$D_j\cap\{R-1\leq|X|<R\}$.

Let $\chi$ be a smooth nondecreasing function on $\mathbb R$
such that $\chi=0$ on $(-\infty,-1]$ and $\chi=1$ on
$[-1/2,\infty)$. Take a smooth convex function $\eta$
such that $\eta=0$ on $(-\infty,-2]$ and $\eta''\geq1$
on $[-1,-1/2]$. Put
\[
    v=(\Xi_j^{-1})^*(\chi(s)k\,\dd X),\qquad
    \psi=\eta(s)\circ\Xi_j^{-1}
\]
on $\Xi_j(D_j\cap B(0,R))$ and extend both $v$ and $\psi$
by zero to $\Omega$. Since $s$ is pluriharmonic, $\psi$
is a bounded plurisubharmonic function on $\Omega$.
Moreover, by the choice of $\chi$ and $\eta$, we have
\[
    i\partial\chi(s)\wedge\bar\partial\chi(s)
    \leq Ci\partial\bar\partial\eta(s).
\]
 By the H\"ormander $L^2$-estimate with weight
$\psi+|x|^2$, we have  $\bar\partial b=\bar\partial v$ and
\[
 \|b\|^2\le C_\Omega\int_{D_j\cap B(0,R)\cap\{s\le-1/2\}} |k|^2 .
\]
By dominated convergence on the fixed
ball, $\limsup_j\|v\|\le1$ and
$$ \limsup_j\|b\|^2\le C_\Omega\int_{\mathcal D\cap\{s\le-1/2\}}|k|^2
\to0, \hbox{ as } A\to\infty$$. 
Notice that $\chi(s)=1$ in a fixed neighborhood of $o$
for sufficiently large $A$ and $j$. Hence, 
$\Xi_j^*b=B_j\,\mathrm dX$ is holomorphic in this
neighborhood. By the mean-value inequality, we thus have
$|B_j(o)|\le C\|b\|$.

Since $\bar\partial b=\bar\partial v$, the form $v-b$
is holomorphic on $\Omega$. We can therefore use it as
a test form in the extremal  characterization of the
Bergman kernel of $\Omega$ at $\Xi_j(o)$. Recalling
that $k(o)=\sqrt{K_{\mathcal D}(o)}$, we obtain
\[
 k_j(o)\ge
 \frac{|\sqrt{K_{\mathcal D}(o)}-B_j(o)|^2}
 {(\|v\|+\|b\|)^2}.
\]
In view of the estimates just obtained, letting first
$j\to\infty$ and then $A\to\infty$, we conclude that
$ 
 \liminf_{j\to\infty}k_j(o)\ge K_{\mathcal D}(o).
$ 
Combining this with \eqref{gap}, we obtain
$c\le c_1c_n$, as desired.
\end{proof}

\subsection{Flatness along the Levi-null direction}\label{contact}
We now make use of the assumption in \eqref{infinite}. At a point of $W_1$ all
regular curves of high contact follow the same null direction.
Write $M$ near $p=0$ as $\rho=\Rea w+\phi(y,z,\Ima w)=\Rea w+O(2)$ with
$y\in\C$ and $z\in\C^{n-1}$.
Choose coordinates so that the Levi form $h$ is
positive definite on the subbundle
\[
 E=\{X\in T^{1,0}M: Xy=0\}.
\]
Let $L$ be the unique smooth $(1,0)$ tangent vector
field satisfying
\[
 Ly=1,\qquad h(L,\bar X)=0\quad\text{for all }X\in E.
\]
WRITE  $\mu=h(L,\bar L)$. When $n=1$, the bundle $E$
is trivial.

\begin{lemma}\label{flatpath}
Assume \eqref{infinite} and let $p\in W_1$.
Then $\mu$ vanishes to infinite order along every
sufficiently short path $x(t)$ that starts from $p$ and
satisfies 
\begin{equation}\label{controlled}
 \dot x=bL+\bar b\bL+\sqrt\mu\,v,\qquad
 |b|^2+|v|^2\le1,
\end{equation}
where  $v(t)\in T_{x(t)}M$ is
measurable, $b$ is a 
bounded measurable function of $t$, and $x(t)$ is absolutely
continuous. The equation and the inequality are understood
to hold almost everywhere.
More precisely,
for every integer $k>2$, there exists a constant $C_k>0$,
independent of $b$ and $\mathbf v$, such that
$ 
 0\le\mu(x(t))\le C_k t^{k-2}
$ 
for all sufficiently small $t\ge0$. (We will write this as $O_k(t^{k-2})$ in what follows.)
 In particular, every iterated
derivative of $\mu$ in the directions $L$ and $\bL$
vanishes at $p$.
\end{lemma}

\begin{proof}
Using the solution of the Bloom conjecture in
\cite{HY21,CHYY26} and \eqref{infinite}, we have
\[
 c^{(1)}(M,p)=a^{(1)}(M,p)=\infty.
\]

Fix an integer $k>2$. By the definition of the
Levi-form type, there exists a smooth nonvanishing
$(1,0)$ tangent vector field $Y$ such that every
word in $Y,\bar Y$ of length less than $k-2$
applied to $g=h(Y,\bar Y)$ vanishes at $p$.
Since $Y(p)$ lies in the Levi kernel, we may normalize
$Y$ so that $Yy=1$.
Note that the vector field $Y-L$  is Levi-orthogonal to $L$. It then follows that
$
 g=\mu+h(Y-L,\overline{Y-L})
 \ge \mu+c|Y-L|^2 $ 
for some positive constant $c$.
Consider the path $q(t)$ determined by
$ 
 \dot q=bY(q)+\bar b\bar Y(q),\qquad q(0)=p.
$ 
Repeating  integration, we see that 
$ 
 g(q(t))=O_k(t^{k-2})
$ 
uniformly in $b$. Hence,
$ 
 \sqrt{\mu(q(t))}+|(Y-L)(q(t))|
 =O_k(t^{k/2-1}).
$ 
It follows that $q(t)$ satisfies \eqref{controlled}
up to an error of order $O_k(t^{k/2-1})$.
Since the square root of a smooth nonnegative function
is locally Lipschitz, it follows from Gronwall's inequality that
$ 
 |x(t)-q(t)|=O_k(t^{k/2}).
$ 
Thus,
$$
 \sqrt{\mu(x(t))}
 \le \sqrt{\mu(q(t))}+C|x(t)-q(t)|
 =O_k(t^{k/2-1}).
$$

The last statement  follows by composing the flows of
$\Rea L$ and $\Ima L$ with independent time parameters
and differentiating at the origin.
\end{proof}

\section{Proof of Theorem~\ref{reduction} in Complex Dimension Two}
\label{two}
In this section, we prove Theorem~\ref{reduction} in complex
dimension two, modulo a rescaling lemma to be established
in Section 5.1 that applies in all dimensions.
Under \eqref{infinite}, every horizontal derivative of
the scalar Levi coefficient vanishes on $W$ by Lemma~\ref{flatpath}.
We shall also use the local sphericity of $M_+$ twice.
First, we derive quantitative estimates for the horizontal
derivatives of the Levi coefficient $h$ near $W$.
Second, we show that, after a suitable rescaling near $W$,
the normalized Levi coefficient converges to an exponential
function. This leads to the scaling model in \eqref{models},
which contradicts \eqref{volgap} by Lemma~\ref{obstruction}.

\subsection{The scalar spherical equation}
Assume $p=0$ and near $p=0$, $M$ is given by
\[
 \rho=\Rea w+\phi(z,t)=\Rea w+O(2), t=\Ima w,\ w|_M=-\phi+it,
 T=\partial_t, v=\rho_z/\rho_w, a=iv/2,\ L=\partial_z+aT .
\]
The pseudooconvex side of $M$, $\Omega$,  is given by $\rho<0$. Note that $w_t=T(w|_M)=-\phi_t+i\ne 0.$ 
Then $Lw=-v$, $\bL w=0$. A direct computation gives
$ 
 [L,\bL]=cT,\ c=L\bar a-\bL a.$ 
Since $Lz=1$ and $Lw=-v$, the corresponding complex
tangent vector in the ambient coordinates is
$e=(1,-v)^t$. One also has
\[
 b:=\bL v=cw_t=\frac{\partial\bar\partial\rho(e,\bar e)}{\rho_w},
 \ h:=ic=\frac{2\partial\bar\partial\rho(e,\bar e)}{1+\phi_t^2}
 \ge0.
\]
 On $M_+$, we  define
\[
 A=L\log h-a_t,\ B=\bar A,\ U=-\bL A=-LB,\
 V=(L-A)U,\ P=(\bL-B)V+\tfrac12U^2 .
\]
Note that  $\bL A-LB=-cT\log h+Tc=0$. It follows that $U$ is real.
\begin{lemma}\label{scalar}
On  $M_+$, define
$ 
 E=2Tc+2c\frac{w_{tt}}{w_t},\ Q=(L-2A)V.
$ 
Then it holds that  
\begin{equation}\label{sphere}
 Q=-(L-2A)(L-A)\bar E.
\end{equation}
Moreover, we have
\begin{equation}\label{transport2}
 P-\bar P=-cTU,\ 
 (L-2A)P=(\bL-B)Q+cTV.
\end{equation}
\end{lemma}
\begin{proof}
The key observation is that local sphericity forces $Lv$
to be a polynomial of degree at most three in $v$ with
CR coefficients. Indeed, for any smooth CR function $f$, we can uniquely write
$ 
 \dd f=f^z\dd z+f^w\dd w,$  where
 $f^w=\frac{Tf}{w_t},\  f^z=Lf+vf^w.$ Taking the exterior derivative and contracting with $\bL$,
we obtain
\[
 (\bL f^z)\dd z+(\bL f^w)\dd w=0.
\]
Thus, both coefficients are CR.


We now let $F$ be a smooth local CR diffeomorphism into the
unit sphere in $\C^2$. Since $F$ has real rank three,
the two column vectors $F^z$ and $F^w$ are linearly independent.
Differentiating $|F|^2=1$ twice along $L$ and using the fact that
$L\bar F=0$, we see that both $LF$ and $L^2F$ are
in  the complex line $F^\perp$. 

Since $\det(LF,L^2F)=0$, $LF=F^z-vF^w$ and
$L^2F=LF^z-vLF^w-(Lv)F^w$, we have
\[
    Lv=\frac{\det(F^z-vF^w,LF^z-vLF^w)}
              {\det(F^z,F^w)}.
\]
Since $F^z$ and $F^w$ are CR, both $LF^z$ and $LF^w$
are linear polynomials in $v$ with CR coefficients.
Hence, $Lv$ is a polynomial in $v$ of degree at most
three with CR coefficients. Put $\mathcal D=b^{-1}\bL$.
Since $\mathcal Dv=1$ and $\mathcal Df=0$ for any CR
function $f$, we have $\mathcal D^4(Lv)=0$.

Recall that $b=cw_t$. Since $Lw_t=-Tv-a_tw_t$ and
$\bL w_t=-\bar a_tw_t$, we have
\[
    \frac{\bL b}{b}=B,\qquad
    \mathcal D(Lv)=\frac{Lb-cTv}{b}=A-2\frac{Tv}{w_t}.
\]
Moreover, since
$\bL(Tv/w_t)=T(\bL v)/w_t=Tb/w_t=E/2$, we obtain
$\mathcal D^2(Lv)=-(U+E)/b$.

Applying $\mathcal D$ twice more and using
\[
 \mathcal D\left(\frac{f}{b^m}\right)
 =\frac{(\bL-mB)f}{b^{m+1}},
\]
we arrive at
\[
 (\bL-2B)(\bL-B)(U+E)=0.
\]
Taking conjugates and recalling that $U$ is real, we see
 \eqref{sphere}.
Finally, the identities in \eqref{transport2} follow
directly from the definitions and the commutator relations
\[
 [L-A,\bL-B]=cT,\qquad
 [L-2A,\bL-B]=cT-U,
\]
together with $(L-2A)(U^2/2)=UV$.
\end{proof}

\subsection{Polynomial test at a minimum}

A horizontal path is a curve satisfying
$\dot x=\lambda L+\bar\lambda\bL$, whose length is defined
to be $\int|\lambda|\,\dd t$. Write
\[
 \Gamma_{q,r}(Z)=\exp\{r(ZL+\bar Z\bL)\}q
\]
for the endpoint of the radial horizontal path starting
at $q$ of length $r|Z|$. Throughout this section, $D$
denotes a word in $L,\bL$, and $|D|$ denotes its length.

\begin{lemma}\label{word}
On compact subcharts, for every word $D$ and every
$0<\eps<1/2$, we have
\begin{equation}\label{bounds}
 |Dh|\le C_{D,\eps}h^{1-\eps},\qquad
 |TDh|\le C_{D,\eps}h^{1/2-\eps}.
\end{equation}
\end{lemma}

\begin{proof}
Fix an integer $m>4$. We shall prove that
\begin{equation}\label{wordstrong}
 |Dh|\le C_m h^{1-|D|/m},\qquad |D|<m.
\end{equation}
The first estimate in \eqref{bounds} then follows by
taking $m$ sufficiently large.

We first explain why it suffices to prove
\eqref{wordstrong} at points $q$ with the following
property:
\begin{equation}\label{halving}
 h(x)\ge \frac12 h(q)
\end{equation}
whenever $x$ can be reached from $q$ by a horizontal
path of length at most $h(q)^{1/m}$.

Indeed, start at any strongly pseudoconvex point $p$
with $h(p)$ sufficiently small. If \eqref{halving}
fails, move to a point where $h$ is less than half
its current value and repeat the procedure.
The total length of the paths so obtained is at most
\[
 h(p)^{1/m}\sum_{j=0}^\infty 2^{-j/m}
 =C_m h(p)^{1/m}.
\]
Thus, the procedure either stops at a point $q$ satisfying
\eqref{halving} or converges to a weakly pseudoconvex
point $q$. In the latter case, all horizontal derivatives
of $h$ vanish at $q$ by Lemma~\ref{flatpath}.

In either case, assuming \eqref{wordstrong} at points
satisfying \eqref{halving}, we have
\[
 |Dh(q)|\le C_m h(p)^{1-|D|/m},\qquad |D|<m.
\]
Since all derivatives of order $m$ are bounded, integrating
backwards along the path from $q$ to $p$, successively
for derivatives of orders $m-1,\ldots,1$, gives the same
estimates at $p$. This proves the reduction.

We now prove \eqref{wordstrong} at points satisfying
\eqref{halving}. Suppose otherwise. Then there is a
sequence of such points $q$ with $\tau=h(q)\to0$ and
\[
 \max_{1\le |D|<m}
 \frac{|Dh(q)|}{\tau^{1-|D|/m}}\longrightarrow\infty.
\]
Choose $r>0$ so that
$
 \max_{1\le |D|<m}r^{|D|}|Dh(q)|=\tau.
$
It follows immediately that $r=o(\tau^{1/m})$.
By \eqref{halving}, on every fixed
disc in $\C$ we thus  have
$ 
 \frac{h(\Gamma_{q,r}(Z))}{\tau}\ge\frac12
$ 
for all sufficiently large indices.

We claim that, after passing to a subsequence,
\[
 \frac{r^{|D|}Dh(\Gamma_{q,r}(Z))}{\tau}
 \longrightarrow \widehat D p_0(Z,\bar Z),
 \qquad |D|<m,
\]
locally uniformly on $\C$, where $p_0$ is a nonconstant
real polynomial satisfying $p_0\ge1/2$, and $\widehat D$
is obtained from $D$ by replacing $L,\bL$ with
$\partial_Z,\partial_{\bar Z}$, respectively.

Indeed, by our choice of $r$, all normalized derivatives
$r^{|D|}Dh(q)/\tau$ of order less than $m$ are bounded.
Passing to a subsequence, we may assume that they all
converge. Moreover, the order of differentiation becomes
 not important in the limit. To see this, recall that
$[L,\bL]=-ihT$. Interchanging two adjacent letters
in a word of length $j<m$ we see an error
of the form
\[
 -i\frac{r^j}{\tau}D_1(hTD_2h)(q)=O(r^2),
 \qquad |D_1|+|D_2|=j-2,
\]
by the product rule and the boundedness of all fixed
derivatives of $h$.
The claim follows from Taylor's formula along the
radial flow, since the normalized remainder on each
fixed disc is $O(r^m/\tau)=o(1)$. Moreover, the limiting
polynomial is nonconstant since at least one normalized
derivative of positive order has modulus one.

Put $K=-(\log p_0)_{Z\bar Z}/p_0$. By the above
convergence and the definitions of $A,U,V$, we have,
along the rescaled radial paths,
\[
    rA\longrightarrow(\log p_0)_Z,\qquad
    r^2U\longrightarrow p_0K,\qquad
    r^3V\longrightarrow p_0K_Z.
\]
Since $E$ and $a_t$ are smooth, multiplying
\eqref{sphere} by $r^4$ and passing to the limit,
we obtain $\partial_Z(K_Z/p_0)=0$.
Since $K$ is real, $K_{\bar Z}/p_0$ is an entire
holomorphic function.

Since $p_0\ge1/2$, it has at most
polynomial growth and hence is a polynomial.
On the other hand,
\[
 K=\frac{|(p_0)_Z|^2-p_0(p_0)_{Z\bar Z}}{p_0^3}.
\]
Thus, both $K$ and $K_{\bar Z}/p_0$ are rational
expressions in $Z,\bar Z$ whose numerators have strictly
smaller degree than their denominators.
It follows that $K_{\bar Z}/p_0$ vanishes identically.
Hence, $K$ is a real constant, which must likewise be zero.
We conclude that $\log p_0$ is harmonic and bounded
from below on $\C$. It is therefore constant. This contradicts
the non-constancy of $p_0$ and proves \eqref{wordstrong}.

Finally, to prove the second estimate in \eqref{bounds},
fix a point $q$ with $h(q)>0$ and write $s=\sqrt{h(q)}$.
Since $\sqrt h$ is locally Lipschitz, we have
$h\le Ch(q)$ along the vertical segment of length $s$
starting at $q$. By the Taylor formula and the first estimate, we arrive at
\[
 |TDh(q)|
 \le C\frac{h(q)^{1-\eps}}{s}+Cs
 \le C'h(q)^{1/2-\eps},
\]
where we have used the boundedness of $T^2Dh$. The estimate extends to the boundary of $\{h>0\}$
by continuity and is immediate in the interior
of $\{h=0\}$.
This completes the proof.
\end{proof}

\subsection{Choosing a path}
For $x(s)=\Gamma_{q,r}(sZ)$ the flow variation is
\begin{equation}\label{var}
 \partial_Z x(s)=srL(x(s))+y(s)T,\qquad
 \dot y=r(Za_t+\bar Z\bar a_t)y-isr^2\bar Z h(x(s)),\quad y(0)=0.
\end{equation}
Indeed, since $z(x(s))=z(q)+srZ$, we have
$\partial_Z x(s)-srL(x(s))=y(s)T$. Differentiating the flow
equation with respect to $Z$ and using $[L,\bL]=-ihT$,
we obtain the equation for $y$ in \eqref{var}.

Let $p$ be a maximum point of $|x|^2$ on $W$. We claim that
there are arbitrarily short radial paths from $p$ meeting $M_+$.
Otherwise, for $r>0$ sufficiently small, $\Gamma_{p,r}(\Delta)
\subset W$. Since $h=0$ on $W$, it follows from \eqref{var}
that $y\equiv0$. Hence, $\Gamma_{p,r}$ is a holomorphic immersion.
This contradicts the fact that the strictly subharmonic function
$|\Gamma_{p,r}|^2$ attains its maximum at $0$.

Take a point $a_0\in M_+$ on one such path and follow the path
backwards from $a_0$ until it first meets $W$. We may assume
that this arc is sufficiently short.  Choose $\ell_0$ larger
than this arc's length so that all horizontal paths from $a_0$ of length
less than $\ell_0$ lie in a fixed compact subset of the coordinate
neighborhood.

For a function $f$ on $M_+$, we write $f=O_*(h^\alpha)$ if
$|Df|\leq C_{D,\eps}h^{\alpha-\eps}$ for every $D$ in
$L,\bL$ and all sufficiently small $\eps>0$. The exponents are
additive under multiplication. By \eqref{bounds},
the differentiation of $1/h$ and $[T,L]=a_tT$, we have
\[
    A,U,V,P=O_*(1),\qquad TA,TU,TV=O_*(h^{-1/2}),
    \qquad E,Q=O_*(h^{1/2}).
\]
Indeed, each horizontal derivative of $h$ divided
by $h$ has exponent zero, while a $T$-derivative
lowers the exponent by at most $1/2$. The estimate
for $Q$ follows from \eqref{sphere}. By \eqref{transport2}
and its conjugate, $$(L-2A)P, \quad (\bL-2B)P=O_*(h^{1/2}).$$

Put $u=C_0-\log h\geq1$. For a strict horizontal path
from $a_0$ of length $\ell<\ell_0$, denote by $q$
its endpoint and by $b$ the maximum of $u$ along
the path. In the arclength parameter, we have
$|(P/h^2)'|\leq C|P/h^2|+Ch^{-7/4}$.
Integrating from $a_0$, we obtain
$|P(q)|\leq C\exp(7b/4-2u(q))$.

Put $M_1=\max(1,|A|,|U|^{1/2},|V|^{1/3})$.
Then $\log M_1=o(u)$ as $u\to\infty$ and
$|u'|\leq CM_1$. For $\eps\rightarrow0$, choose paths
whose values of
\[
    (\ell_0-\ell)M_1(q)
    \exp\{-\eps b-(b-u(q))^2/b\}
\]
are within a factor $1+o(1)$ of the supremum.
Since $\log M_1=o(u)$, the supremum is finite for
each $\eps>0$. Moreover, it tends to infinity as
$\eps\to0$. Indeed, along the reversed path ending
at $W$, consider the intervals between the last
time $u=k$ before the first time $u=k+1$ and that
first time. Since these intervals are disjoint,
their lengths tend to zero. Hence, there are points
on these intervals at which $M_1\to\infty$ and
$b-u\leq1$. For the chosen paths, we thus have
\[
    (\ell_0-\ell)M_1(q)\to\infty,\qquad
    \frac{(b-u(q))^2}{b}
    \leq\log(\ell_0M_1(q))=o(u(q)).
\]
Consequently, $b-u(q)=o(u(q))$.

Put $r=1/M_1(q)$. Append any horizontal path of length
at most $Rr$, where $R>0$ is fixed, and stop if $M_1$
doubles. Along this path, $u$ changes by $O_R(1)$,
so that no weak point can occur. Since $b-u(q)=o(b)$,
the exponent in the above expression changes by
$o(1)$, and the length factor has relative change
$o(1)$. By the choice of the paths, $M_1$ cannot
double. Moreover, throughout these extensions,
$rM_1\leq1+o(1)$, $u=u(q)+O_R(1)$ and $P=o(1)$.

\subsection{The limiting plane}

On $\Gamma=\Gamma_{q,r}$, put
$H_j=h\circ\Gamma/h(q)$ and
$(A_j,U_j,V_j)=(rA,r^2U,r^3V)\circ\Gamma$.
These functions and $1/H_j$ are locally bounded.
By \eqref{var}, $y(1)=O_R(r^2h(q))$. Hence, the
products of $y(1)$ with $T\log h,TA,TU,TV$ tend
uniformly to zero since each of these derivatives
is $O_R(h(q)^{-3/4})$. By the chain rule, we obtain
the following equations modulo locally uniform
$o(1)$ errors, including the terms $r^4Q$ and $r^4P$.
Writing $\partial=\partial_Z$ and
$\bar\partial=\partial_{\bar Z}$, the limiting
equations are given by
\begin{equation}\label{plane}
\begin{gathered}
    \partial\log H=A,\qquad \bar\partial A=-U,\qquad
    \partial U=V+AU,\\
    \partial V=2AV,\qquad \bar\partial V=\bar A V-U^2/2.
\end{gathered}
\end{equation}
Since $H_j,U_j$ are real, the first derivatives of
$H_j,U_j,V_j$ are locally bounded. Moreover, by the
interior Cauchy--Green estimates and the local
boundedness of $\bar\partial A_j$, $A_j$ is locally
uniformly H\"older continuous of every order less
than one. Passing to a locally uniformly convergent
subsequence on $\C$, we obtain \eqref{plane} in the
sense of distributions and hence in the smooth
sense by interior regularity for $\bar\partial$ and
its conjugate.
Note that $H>0$, $H(0)=1$, $|A|\leq1$ and
$\max(|A|,|U|^{1/2},|V|^{1/3})(0)=1$.
Put $K=U/H$. Then $K$ is real. It follows from \eqref{plane}
that $K_Z=V/H$, $K_{ZZ}=AK_Z$ and $K_{Z\bar Z}=-HK^2/2$.
Since $H_Z=AH$, we have
$\partial_Z(|K_Z|^2/H)=-K^2K_Z/2$. Hence,
$|K_Z|^2/H+K^3/6=C$ for some real constant $C$.

Put $D(t)=C-t^3/6$. Note that $D(K)=|K_Z|^2/H\geq0$.
For $1+D(t)>0$, put
$\Phi(t)=\int_{-\infty}^t(1+D(s))^{-1}\,\dd s$.
The integral converges since $D(s)\sim |s|^3/6$ as
$s\to-\infty$. A direct computation gives
\[
    (\Phi(K))_{Z\bar Z}
    =H(D\Phi')'(K)
    =-\frac{HK^2}{2(1+D(K))^2}.
\]
Thus, $\Phi(K)$ is a positive superharmonic function on $\C$
and hence is constant by Liouville's theorem. It follows that
$K\equiv0$ and thus $U=V=0$. By \eqref{plane}, $A$ is a bounded
entire function and hence $A\equiv\omega$ for some constant
$\omega$. By the normalization at $0$, we have $|\omega|=1$.
Since $(\log H)_Z=\omega$ and $H(0)=1$, we obtain
$H=e^{2\Rea(\omega Z)}$.

We now apply Lemma~\ref{scale} below with $\mu=h$ and $N=1/r$.
In this case the strong block is empty. Since $\log N=o(u(q))$,
we have $\ell=r\sqrt{h(q)}=O(N^{-m})$ for every fixed $m>0$.
Moreover, by \eqref{var}, $Y=O_R(\ell^2)$. Thus, we obtain
the model \eqref{models}, which contradicts \eqref{volgap}
by Lemma~\ref{obstruction}. This completes the proof of
Theorem~\ref{reduction} in complex dimension two.
\hfill$\square$

\section{The least Levi direction in higher dimensions}\label{graph}

We continue the proof of Theorem~\ref{reduction} for $n\geq2$
under the assumption \eqref{infinite}. Recall that, by
Lemma~\ref{obstruction} and \eqref{volgap}, $\Omega$ cannot
admit the scaling limit \eqref{models}.

Fix a smooth defining function and denote by
$\lambda_1\leq\cdots\leq\lambda_n$ the eigenvalues of its Levi
form with respect to the Euclidean metric on the complex
tangent space. Put $D=\prod_i\lambda_i$ and
$T=\sum_i\prod_{j\neq i}\lambda_j$.
Note that a point of $W$ has Levi corank one if and only
if $T>0$. We shall first show that $T=0$ on $W$ and
then establish a lower bound for $D$ in terms of
$\lambda_2$ on $M_+$. In what follows, we denote the
vertical derivative by $T_0$.

\subsection{Graph coordinates}

In uniformly sized unitary graph charts, put
$\rho=\Rea w+\phi(\xi,s)$, where $s=\Ima w$ and
$\xi=(y,z)\in\C\times\C^d$ with $d=n-1$.
Here, $\rho$ is the graph defining function, and all
its jets are uniformly bounded on smaller boxes.
Put $T_0=\partial_s$, $w_s=i-\phi_s$,
$c_i=-\rho_i/\rho_w$, $d_i=c_i/(2i)$,
$D_i=\partial_{\xi_i}+d_iT_0$ and $b_i=-T_0d_i$.
Write $[D_i,\bD_j]=-ih_{i\bar j}T_0$.
The fields $D_i$ lift to $\partial_{\xi_i}+c_i\partial_w$
and commute with each other. Moreover, $h$ is
$2/(1+\phi_s^2)$ times the graph Levi matrix with
respect to these lifts. Put
\[
    \theta=\dd s-\sum_i(d_i\dd\xi_i+
    \bar d_i\dd\bar\xi_i),\qquad
    \dd w=\sum_i c_i\dd\xi_i+w_s\theta.
\]
We use $0$ for the $y$ index, while the strong indices
$i,j,k$ range from $1$ to $d$ unless otherwise stated.
Where the strong block $H=(h_{i\bar j})_{i,j>0}$
is positive definite, put $L=D_0+\sum a^kD_k$ with
$h(L,\bD_j)=0$, $\mu=h(L,\bL)=\det h/\det H$ and
$b_L=b_0+\sum a^kb_k$.
Using column vectors, we write $P_j^k=D_ja^k$,
$A_j^k=\bD_ja^k$, $K=\bL a$, $g=L\log\mu$ and
$j_0=L\log\det H$.

By the Jacobi identity, we have
$(D_i+b_i)h_{k\bar l}=(D_k+b_k)h_{i\bar l}$,
also for index $0$. 

Differentiating the orthogonality equations and using
the above identity and its conjugate, we obtain
\begin{equation}\label{transport}
\begin{aligned}
    LH&=-P^tH-b_LH,\qquad
    \sum_kK^kh_{k\bar j}=-\bD_j\mu-\bar b_j\mu,\\
    [\bL,L]&=i\mu T_0+\sum_k(K^kD_k-\bar K^k\bD_k).
\end{aligned}
\end{equation}
In particular, $j_0=-\tr P-d b_L$.

Put $J_H=\det H$ and denote by $G_0$ the Euclidean
Gram matrix of the graph lifts. In this frame, the Levi matrix of the
fixed defining function is $fh$ for some smooth positive
function $f$. All derivatives of $f$ and $1/f$ are uniformly
bounded. Comparing the constant and linear terms in $s$ in
$\det(fh+sG_0)=\det G_0\prod_{j=1}^n(\lambda_j+s)$, we obtain
\begin{equation}\label{adj}
    D=\frac{f^nJ_H\mu}{\det G_0},\qquad
    T=\frac{f^{n-1}\tr((\adj h)G_0)}{\det G_0}.
\end{equation}
Since the matrix of $h$ in the frame $L,D_1,\ldots,D_d$
is $\operatorname{diag}(\mu,H)$, we have
\[
    \tr((\adj h)G_0)
    =J_H\big(\|(1,a)\|_{G_0}^2+
      \mu\tr(H^{-1}(G_0)_{\rm str})\big),
\]
where $(G_0)_{\rm str}$ denotes the strong block of $G_0$.

\subsection{A curvature identity}

In this subsection, all indices range from $0$ to $d$.
On $M_+$, since the Levi matrix
$h=(h_{i\bar j})$ is positive definite, we may uniquely
define the coefficients $\Gamma^p_{ik}$ by
\[
    \mathcal C_{ik\bar l}
    :=(D_i+b_i)h_{k\bar l}
    =\sum_{p=0}^d\Gamma^p_{ik}h_{p\bar l}.
\]
Note that $\Gamma^p_{ik}=\Gamma^p_{ki}$ by the Jacobi
identity established above. Put
\[
    R_{i\bar j k\bar l}
    :=\sum_{p=0}^d(\bD_j\Gamma^p_{ik})h_{p\bar l},
    \qquad
    E_{i\bar j}:=-iT_0h_{i\bar j}.
\]

We shall show that the local sphericity of $M_+$
implies the existence of a smooth complex matrix-valued
function $S=(S_{i\bar j})$ such that
\begin{equation}\label{curv}
    R_{i\bar j k\bar l}
    =(h\odot S)_{i\bar j k\bar l}
    +h_{k\bar l}E_{i\bar j}
    +h_{i\bar l}E_{k\bar j},
\end{equation}
where
\[
\begin{aligned}
    (h\odot S)_{i\bar j k\bar l}
    :={}h_{i\bar j}S_{k\bar l}
        +h_{k\bar j}S_{i\bar l}
        +h_{i\bar l}S_{k\bar j}
        +h_{k\bar l}S_{i\bar j}.
\end{aligned}
\]

Let $F$ be a local developing map and put $F_i=D_iF$.
The vectors $F_i$ span $F^\perp$, and $T_0F$ is
transverse to $F^\perp$ since $F$ has maximal real rank.
Since $\bD_jF=0$, we have
$\bD_jF_k=ih_{k\bar j}T_0F$. Differentiating $F^*F_k=0$
along $D_i$, we see that $D_iF_k\in F^\perp$.
Write $D_iF_k=\sum_p C^p_{ik}F_p$ and
$T_0F_i=\sum_p M_i^pF_p+\tau_iT_0F$.
Commuting $\bD_j$ and $D_i$, we obtain
\[
    \bD_jD_iF_k=i\mathcal C_{ik\bar j}T_0F
    +ih_{k\bar j}T_0F_i+ih_{i\bar j}T_0F_k.
\]
Comparing the coefficients of $T_0F$ and $F_p$,
we obtain
\[
    C^p_{ik}=\Gamma^p_{ik}+\tau_i\delta_k^p+\tau_k\delta_i^p,
    \qquad
    \bD_jC^p_{ik}=ih_{k\bar j}M_i^p+ih_{i\bar j}M_k^p.
\]
Putting $S_{i\bar l}=i\sum_pM_i^ph_{p\bar l}$ and
$B'_{i\bar j}=-\bD_j\tau_i$, we have
\[
    R_{i\bar j k\bar l}
    =h_{k\bar j}S_{i\bar l}+h_{i\bar j}S_{k\bar l}
     +h_{k\bar l}B'_{i\bar j}+h_{i\bar l}B'_{k\bar j}.
\]
On the other hand, by differentiating the definition of
$\Gamma$, we obtain
\[
    R_{i\bar j k\bar l}
    =(\bD_j+\bar b_j)\mathcal C_{ik\bar l}
     -\sum_p\Gamma^p_{ik}\overline{\mathcal C_{jl\bar p}}.
\]
Since $[\bD_j+\bar b_j,D_i+b_i]
=ih_{i\bar j}T_0-iT_0h_{i\bar j}$ and
$\mathcal C$ is symmetric in its first two indices, we see that 
$R_{i\bar j k\bar l}-h_{k\bar l}E_{i\bar j}
-h_{i\bar l}E_{k\bar j}$ is symmetric in $j,l$.

Write $B''=B'-E-S$. By the above symmetry, we have
\[
h_{k\bar l}B''_{i\bar j}+h_{i\bar l}B''_{k\bar j}
=h_{k\bar j}B''_{i\bar l}+h_{i\bar j}B''_{k\bar l}.
\]
In an $h$-orthonormal frame, letting $l=k$ and summing
over $k=0,\ldots,d$, we obtain
$(d+1)B''_{i\bar j}=\delta_{ij}\operatorname{tr}B''$.
Thus $B''$ is a scalar multiple of $h$.
 Absorbing half
this scalar multiple into $S$, we obtain \eqref{curv}.

\subsection{spherical identities}

Along sequences $N\to\infty$, we say that a quantity
is polynomially bounded if it is $O(N^C)$ for some
fixed $C$, and denote by $\rr$ a quantity which is
$O(N^{-m})$ for every fixed $m>0$. We call such errors
\emph{rapid}. This notation does not imply any derivative
estimates. Statements valid along arbitrary such
sequences are uniform under the same bounds by passing
to a violating sequence.

If $\|H^{-1}\|\leq N^C$ at a point, then this bound
holds up to a factor of two on a ball of radius $N^{-B}$
for sufficiently large $B$. Every fixed jet of
$a,H^{-1},\mu,P,A$ is polynomially bounded there.
On a smaller ball, Taylor's inequality gives
$|\dd\mu|\leq\poly\sqrt\mu$. In particular, $\sqrt\mu$
has a polynomial Lipschitz bound.

Returning to strong indices, put $\alpha=g+b_L$,
$\beta_i=D_i\log\mu+b_i$, $C_{i\bar j}=\bD_jD_i\mu$,
$\eta_i=D_i\mu/\sqrt\mu$ and $Q=\eta^*H^{-1}\eta$.
Put $B_{ik}=\sum_p H_{k\bar p}\overline{A_i^p}$ and
define $G^p_{ik}$ by $\sum_pG^p_{ik}H_{p\bar l}
=(D_i+b_i)H_{k\bar l}$. All fixed jets of $G$ are
polynomially bounded. Regarding $\Gamma$ as a
bilinear array and writing $Dv=\sum_kv^kD_k$ for
a column $v$ in the following identities, we obtain
\[
\begin{gathered}
    \Gamma_{LL}=\alpha L-D(La),\qquad
    \Gamma_{iL}=\beta_i L-D(P_{\cdot i}),\\
    \Gamma_{ik}=-\mu^{-1}B_{ik}L+\sum_pG^p_{ik}D_p
\end{gathered}
\]
by differentiating the pairings with $\bL,\bD_l$.
In particular, $B$ is symmetric.

To compute $R$ in moving arguments, we differentiate
$\Gamma_{XZ}$ in the fixed graph frame and subtract
$\Gamma_{\partial^0_{\overline Y}X,Z}
+\Gamma_{X,\partial^0_{\overline Y}Z}$, where
$\partial^0$ differentiates only the coefficients
of a field. For instance, since
$[\bD_j,L]=\sum_pA_j^pD_p$, the identity
$R_{L\bar jL\bar l}=0$ in \eqref{curv} gives
$\sum_k(-LA+\alpha A+PA)_j^kH_{k\bar l}=0$.
Commuting also with $\bL$, we obtain
\begin{equation}\label{Aeq}
    LA=(\alpha I+P)A,\quad
    \bL A=(\bD_jK^k)_{kj}-A\bar P,\quad
    \bL P=(D_jK^k)_{kj}-A\bar A.
\end{equation}

Denote by $\mathcal P$ an expression with polynomially
bounded jets, and by $\mathcal E$ such an expression
of order $O(\poly(\mu+|\dd\mu|))$. For strong arguments,
the above computation gives
\begin{equation}\label{contract}
    R_{i\bar j k\bar l}
    =-\mu^{-1}B_{ik}\overline{B_{jl}}+\mathcal P.
\end{equation}

We compute the remaining contractions in a constant
strong basis with $H=I$ at the point, so that $B=\bar A$.
Put $s=S_{L\bL}$, $s_j=S_{L\bar j}$,
$t=\sum_iS_{i\bar i}$, $p_j=\sum_iA_j^i\beta_i$
and $|A|^2=\sum_{i,j}|A_j^i|^2$.
We have the following identities:
\[
\begin{array}{c|c|c}
 &\text{By \eqref{curv}}&\text{In graph coordinates}\\ \hline
 \mu\sum_{i,k}R_{i\bar i k\bar k}
 &2(d+1)\mu t+\mathcal E&-|A|^2+\mathcal E\\
 \sum_iR_{i\bar i L\bL}
 &ds+\mu t+\mathcal E&\tr C-Q+|A|^2+\mathcal E\\
 R_{L\bL L\bL}/\mu
 &4s+\mathcal E&\bL\alpha+2Q+\mathcal E\\
 R_{L\bar j L\bL}/\mu
 &2s_j+\mathcal P&\bD_j\alpha-2p_j\\
 \sum_iR_{L\bar j i\bar i}
 &(d+1)s_j+\mathcal P&p_j+\mathcal P
\end{array}
\]
Indeed, by orthogonality, $E_{L\bL}=-iT_0\mu$.
The second entry in the last column is
$\mu\sum_i\bD_i\beta_i+|A|^2$, the third is
$\bL\alpha-2\sum_iK^i\beta_i$, and the last is obtained
by differentiating $\beta_iL-D(P_{\cdot i})$ along
$\bD_j$ and subtracting $\sum_pA_j^p\Gamma_{ip}$.
Using \eqref{transport} for $K$ and eliminating
$s,t,s_j$, we obtain
\begin{align}
    \bL\alpha&=\tfrac4d\tr C-(2+\tfrac4d)Q+
    (\tfrac4d+\tfrac2{d(d+1)})|A|^2+\mathcal E,
    \label{tracealpha}\\
    \bD_j\alpha&=(2+\tfrac2{d+1})p_j+\mathcal P.
    \label{mixedalpha}
\end{align}
In the original frame, all strong contractions are
taken with $H$. These identities hold with the stated
jet bounds for the errors since $H^{-1}$ and its fixed
derivatives are polynomially bounded. In particular,
$|\bL g|\leq\poly$ on the strict locus if
$\|H^{-1}\|\leq N^C$.

\section{A common rescaling and the exclusion of corank one}\label{redone}
\subsection{Realization of the exponential model}

We shall realize the exponential profile by holomorphic
coordinates. In Section~\ref{two}, we take
$(y,s,\mu,T_0)=(z,t,h,T)$ with the strong block empty.
In particular, all terms in $a,A,P$ of
Section~\ref{graph} with strong indices disappear.

In the notation of Section~\ref{graph}, put
\[
    x(t,U)=\exp\big(tr(UL+\overline U\bL)\big)x_0,\qquad
    \Gamma(U)=x(1,U).
\]
Note that $x(t,U)=\Gamma(tU)$. For
$X=r(UL+\overline U\bL)$, put
$Y=\partial_Ux-trL(x)$. Differentiating the flow equation,
we obtain $\dot Y=\dd X\,Y+tr^2\overline U[L,\bL]$,
with $Y(0)=0$ and $\dd y(Y)=\dd\overline y(Y)=0$.
Since $\theta(X)=0$ and $\dd\theta(X,\cdot)$ annihilates
the strong directions, we obtain
\begin{equation}\label{theta}
    \frac{\dd}{\dd t}\theta(Y)
    =\dd\theta(X,T_0)\theta(Y)-itr^2\overline U\mu.
\end{equation}

\begin{lemma}\label{scale}
Let the centers $x_*=x_0$ and scales $r\rightarrow0$
vary along a sequence $N\to\infty$. Put
$\delta=\sqrt{\mu(x_*)}>0$ and $\ell=r\delta=\rr$.
Suppose that the radial flows exist on each fixed
parameter disc, $\|H^{-1}\|$ is polynomially bounded,
and
\[
\begin{gathered}
    \frac{\mu\circ\Gamma}{\delta^2}
    \longrightarrow F(U)=e^{2\Rea(\omega U)},\qquad
    |\omega|=1,\\
    r(1+|a|)=o(1),\qquad Y=\ell\rr,\qquad
    rA=\rr,\qquad r\bL P=\rr,
\end{gathered}
\]
uniformly on compact subsets. Then \eqref{models} occurs.
\end{lemma}

\begin{proof}
Translate the graph to $x_*$ with the axes fixed.
Since $r(1+|a|)=o(1)$, the paths shrink to their centers.
After passing to a subsequence, we may assume that
$\phi_s(x_*)\to t_0$. Put $w_s^\infty=i-t_0$,
$p_w=(1-it_0)/2$ and $\beta=(1+t_0^2)/2$.
Note that $2p_wiw_s^\infty=-2\beta$.
Write $\Gamma(U)=(rU,Z(U),W(U))$ and
$\epsilon_0=\ell^2$.
Since $\dd\theta(X,T_0)=o(1)$, it follows from
\eqref{theta} that
\begin{equation}\label{normal}
    \frac{\theta(Y(1,U))}{\epsilon_0}
    \longrightarrow-i\overline U M(U),\qquad
    M(U)=\int_0^1 tF(tU)\,\dd t.
\end{equation}

By the hypotheses and the chain rule, we have
$\partial_{\overline U}(P\circ\Gamma)=\rr$.
By the Cauchy--Green formula, there exists a holomorphic
matrix $P_0=P\circ\Gamma+\rr$. Let $J_0$ be a solution
of $J_0'=rP_0J_0$ with
$J_0(0)^tH(x_*)\overline{J_0(0)}=I$.
By uniqueness, $J_0$ is invertible. Put
$\HH=J_0^t(H\circ\Gamma)\overline J_0$.
It follows from \eqref{transport} and the estimate
for $Y$ that
$\partial_U\HH=-r(b_L\circ\Gamma)\HH+
J_0^t\rr\,\overline J_0$.
Since $H^{-1}$ is polynomially bounded, for any constant
vector $v\neq0$, we have
\[
    \partial_U\log(v^t\HH\overline v)
    =-r(b_L\circ\Gamma)+\rr.
\]
Integrating along the radial segments and using the
conjugate equation, we obtain $\HH=I+o(1)$.
In particular, $J_0$ and $J_0^{-1}$ are polynomially
bounded. Note that no derivatives of
$P_0-P\circ\Gamma$ are used here.

Put $c=(c_k)_{k>0}$ and denote by $B^0$ the symmetric
matrix with entries $B^0_{kl}=D_kc_l$. Applying the
bracket to $w$, we obtain $\bD_jc_i=ih_{i\bar j}w_s$.
Hence, $\bL c_k=0$ and
$r\bL B^0_{kl}=-r\sum_j\overline{A_k^j}\bD_jc_l=\rr$.
By the variation formula,
$\partial_{\overline U}Z=\ell\rr$,
$\partial_{\overline U}(c\circ\Gamma)=\ell\rr$ and
$\partial_{\overline U}(B^0\circ\Gamma)=\rr$.
By the Cauchy--Green formula, there exist holomorphic
functions $Z_0,c^{\mathrm h},B_0$, with $B_0$ symmetric,
approximating $Z,c\circ\Gamma,B^0\circ\Gamma$ with
errors $\ell\rr,\ell\rr,\rr$, respectively.

Since $\dd w=\sum_i c_i\dd\xi_i+w_s\theta$ and
$w_s\to w_s^\infty$ uniformly, it follows from
\eqref{normal} that
\[
    \epsilon_0^{-1}\partial_{\overline U}
    \big(W-c^{\mathrm h}(Z-Z_0)\big)
    \longrightarrow iw_s^\infty UM(U).
\]
Here we have used the fact that
$(c\circ\Gamma-c^{\mathrm h})\partial_{\overline U}Z
=\ell^2\rr$. Put $\mathcal B(U)=1/(2|\omega|^2)
+(U/\overline\omega)\int_0^1F(tU)\,\dd t$.
A direct computation gives $\partial_{\overline U}\mathcal B=UM$
and $\Rea\mathcal B=F/(2|\omega|^2)$.
Hence, there exists a holomorphic function $W_0$ such that
$W-c^{\mathrm h}(Z-Z_0)=W_0+\epsilon_0iw_s^\infty
\mathcal B+o(\epsilon_0)$. Put $\Gamma_0=(rU,Z_0,W_0)$.
By Taylor's formula, we have
\begin{equation}\label{center}
    \epsilon_0^{-1}\rho(\Gamma_0)\longrightarrow\beta F.
\end{equation}
Indeed, the linear term in the expansion of $\rho$
at $\Gamma$ is
$2\Rea\{\rho_w(\Gamma)[W_0-W-c(\Gamma)(Z_0-Z)]\}$.
Since $\rho_w(\Gamma)\to p_w$ and
$|\Gamma_0-\Gamma|=\ell\rr$, the quadratic error divided
by $\epsilon_0$ is rapid. Hence, \eqref{center} follows.

For $v_0=J_0(U)V$, put
\[
\begin{aligned}
    \Psi(U,V,S)=\bigg(&rU,Z_0+r\delta v_0,\\
    &W_0+r\delta c^{\mathrm h}v_0
    +\frac{\epsilon_0}{2}B_0[v_0,v_0]
    +\frac{\beta\epsilon_0}{2p_w}S\bigg).
\end{aligned}
\]
By the triangular form of $\Psi$ and the invertibility
of $J_0$, $\Psi$ is a holomorphic embedding.
Extend $c$ off the graph by $-\rho_z/\rho_w$.
Since $c^{\mathrm h}-c(\Gamma_0)=\ell\rr$, the linear
term in $V$ in the expansion of $\rho\circ\Psi$ at
$\Gamma_0$, divided by $\epsilon_0$, tends to zero.
Differentiating $\rho_l+\rho_wc_l=0$ along $D_k$, we obtain
$\rho''(D_k,D_l)+\rho_w B^0_{kl}=0$, where $\rho''$ denotes
the $(2,0)$ Hessian of $\rho$. Thus, the pure quadratic terms
in $V$ cancel up to a rapid error after division by $\epsilon_0$.
Indeed, in computing the quadratic terms, we may replace
$\Gamma_0,c^{\mathrm h},B_0$ by $\Gamma,c\circ\Gamma,B^0\circ\Gamma$,
respectively, up to rapid errors, since $J_0$ is polynomially
bounded.

Recall that $v_0=J_0V$ and $\HH=I+o(1)$. Hence, the Hermitian
part divided by $\epsilon_0$ is
\[
    \frac{1+(\phi_s\circ\Gamma)^2}{2}
    v_0^t(H\circ\Gamma)\overline v_0+\rr
    =\beta|V|^2+o(1).
\]
Since $r\delta N^C\to0$ for every fixed $C>0$, the higher order
terms tend to zero after division by $\epsilon_0$. The term
linear in $S$, divided by $\epsilon_0$, tends to $\beta\Rea S$
since $\rho_w(\Gamma_0)\to p_w$. It follows from \eqref{center}
that
\[
    (\beta\epsilon_0)^{-1}\rho\circ\Psi
    \longrightarrow\Rea S+|V|^2+F(U)
\]
locally uniformly. Replacing $U$ by $U/\omega$, we obtain
\eqref{models}. Indeed, for each positive integer $k$, we carry
out the above construction on $|U|<k+1$. Choose the index
sufficiently large so that $\Psi(B(0,k))$ lies in the coordinate
neighborhood and the error on $B(0,k)$ is less than $1/k$. By passing to a subsequence, we can assume that  both the centers and the unitary
frames converge. We fix a defining function
$\rho_0=f_j\rho_j$ in the $j$th chart.
Since $\{f_j\}$ are uniformly positive with uniformly bounded
first derivatives and the images of compact sets shrink
to the centers, we have
$(f_j\circ\Psi_j)/f_j(x_{*,j})\to1$ locally uniformly.
Thus, the same scaling limit holds for $\rho_0$ after
adjusting the normalizing constants.
\end{proof}

\subsection{A logarithmic derivative estimate}

For two points $x,y$ in the coordinate neighborhood, denote by
$d_c(x,y)$ the infimum of the times required to join $x$ to $y$
by a path satisfying \eqref{controlled} in this neighborhood.
Put $d_c(x,y)=+\infty$ if no such path exists.

Suppose $H>0$. For $x$ in a smaller coordinate neighborhood and
$t>0$ sufficiently small, the closed $d_c$-ball of radius $t$
centered at $x$ is compact and each point of this ball can be
joined to $x$ by a shortest path. Indeed, the paths have uniformly
bounded speed. Passing to a subsequence, we may assume that the
paths converge uniformly and the controls converge in the weak-$*$ topology of
 $L^\infty$. Since $\sqrt\mu$ is locally Lipschitz and the
unit ball of the controls is convex and closed, the limiting
path still satisfies \eqref{controlled}. On $M_+$, $d_c$ induces
the usual topology since $\mu>0$ and $v$ may be chosen in any
real tangent direction.

\begin{lemma}\label{control}
On a smaller coordinate neighborhood with $H\geq cI$, there
exists $s>0$ such that $|g(x)|\min\{s,d_c(x,W)\}\leq C$ for
$x\in M_+$. Moreover, if the coordinate neighborhood contains
no point of $W_1$, then $|g|\leq C(1+\|H^{-1}\|)^B$ on $M_+$.
In the latter estimate, $C,B$ are uniform for unitary
graphs with bounded slopes and a fixed margin to the
boundary of the chart.
\end{lemma}

\begin{proof}
Suppose that either estimate does not hold. Then there
exist strict control balls of radius $\sigma$ centered
at $x$ on which $\|H^{-1}\|\leq N^{O(1)}$, with
$\sigma|g(x)|$ larger than every power of $N\to\infty$.
For the first estimate, take
$\sigma=\frac12\min\{s,d_c(x,W)\}$ and let $N$ tend to
infinity sufficiently slowly. For the second estimate,
take a sequence of points $x$ such that
$|g(x)|>(j+2+\|H^{-1}(x)\|)^j$ and put
$N=j+2+\|H^{-1}(x)\|$. On an ordinary ball of inverse
polynomial radius centered at $x$, $H$ is positive
definite with the required bound for $H^{-1}$.
Since the ball contains no point of $W_1$, it is
strictly pseudoconvex. By the polynomial bounds for
the speed of the controls, it contains a control
ball of inverse polynomial radius.

Let $x_*$ be a maximum point of
$(\sigma-d_c(x,z))|g(z)|$ on the above closed ball
and put $r=1/|g(x_*)|$. By the triangle inequality,
we have $|g|\leq2/r$ on the ball centered at $x_*$
of radius $(\sigma-d_c(x,x_*))/2$. By comparison
with the value at $x$, this radius divided by $r$
is larger than every power of $N$. In particular,
$r=\rr$.

Consider the radial flows constructed above.
On each fixed parameter disc, the travel time of
these flows is $O(r)$. Integrating $|g|\leq2/r$,
we obtain $\mu\approx\delta^2$, where
$\delta=\sqrt{\mu(x_*)}$. By Taylor's inequality,
\[
    \delta^2/r=|L\mu(x_*)|\leq\delta\poly,
\]
and hence $\delta\leq r\poly$.
On the real ball of radius $r\delta$ centered at
each endpoint, we still have $\sqrt\mu\approx\delta$
by the polynomial Lipschitz bound for $\sqrt\mu$.
Moreover, this ball is accessible with additional
travel time $O(r)$. Hence, $|L\mu|\leq C\delta^2/r$
there. Taking difference quotients at scale $r\delta$
and using the polynomial bounds for the second
derivatives of $L\mu$, we obtain
$|\dd g|\leq\poly/(r^2\delta)$.

By \eqref{transport}, $|[\bL,L]|\leq\delta\poly$.
It follows from the variation equation and
$|\dd X|\leq r\poly$ that $Y=O(r^2\delta\poly)$.
Since $|\bL g|\leq\poly$, we obtain
\[
    \partial_{\overline U}(rg\circ\Gamma)=O(r\poly),
    \qquad
    \partial_U\log(\mu\circ\Gamma)
    =rg\circ\Gamma+O(r^2\poly).
\]
By the Cauchy--Green formula and Montel's theorem,
after passing to a subsequence, $rg\circ\Gamma$
converges locally uniformly to a bounded entire
function with modulus one at $0$. Hence, the limit
is a constant $\omega$ with $|\omega|=1$.
Integrating the second identity above, we obtain
$\mu\circ\Gamma/\delta^2\to e^{2\Rea(\omega U)}$.
Since $r=\rr$ and the jets are polynomially bounded,
the remaining hypotheses of Lemma~\ref{scale} are
satisfied. Thus, we obtain the model \eqref{models},
which contradicts Lemma~\ref{obstruction} and
\eqref{volgap}.
\end{proof}

\subsection{Exclusion of points of Levi corank one}

Suppose that $W_1\neq\varnothing$. Near any point of
$W_1$, fix a positive strong block. Since every weak
point in this box belongs to $W_1$, Lemma~\ref{flatpath}
applies at every weak endpoint. Suppose that a short
controlled path joins a weak point to a strict point.
Take a strict point just after the last weak time
and reverse a shortest path from this point to $W$.
Denote the reversed path by $x(t)$, $0\leq t\leq t_0$.
Then $x(0)\in W$ and $d_c(x(t),W)=t$. Since
$|\dd\mu|\leq C\sqrt\mu$, it follows from \eqref{controlled}
and Lemma~\ref{control} that
$|(\log\mu\circ x)'(t)|\leq2|g(x(t))|+C\leq C'/t$
almost everywhere. Integrating from $t$ to $t_0$, we obtain
$\mu(x(t))\geq\mu(x(t_0))(t/t_0)^{C'}$, contradicting
Lemma~\ref{flatpath}. Thus, all sufficiently short radial paths starting at a point
of $W_1$ lie in $W$. Since $\mu=\dd\mu=0$ on $W$ in this
neighborhood, we have $K=0$ and $[\bL,L]=0$ along these paths
by \eqref{transport}. It follows from the variation equation
that $Y=0$. Hence, $\partial_U\Gamma=rL\circ\Gamma$, and
$\Gamma$ is an immersed holomorphic disc in $W$.

Let $x_*$ be a maximum point of $Te^{A_0|x|^2}$ on $W$,
where $A_0>0$ will be chosen later. Since $W_1\neq\varnothing$,
we have $T(x_*)>0$ and hence $x_*\in W_1$. Take unitary
coordinates centered at $x_*$ such that $\dd\phi(x_*)=0$
and the $y$-axis is the Levi null direction at $x_*$.
Then $a(x_*)=0$.

We claim that $\Rea\bL L\log T(x_*)\geq-C$, where $C$ is
independent of the positive Levi eigenvalues at $x_*$.
Indeed, on the above disc through $x_*$, $\mu=0$. By
\eqref{adj}, we have
\[
    \log T=\log J_H+\log\|(1,a)\|_{G_0}^2
    +(n-1)\log f-\log\det G_0.
\]
Since $G_0=I$, $\dd G_0=0$ and $a=0$ at $x_*$, we have
$\bL L\log\|(1,a)\|_{G_0}^2=|La|^2+O(1)$ there.
Moreover, $\bL a=0$ along the disc. Hence, the mixed
derivatives of the last two terms are uniformly bounded
at $x_*$.

Note that $j_0=L\log J_H=-\tr P-d b_L$ and
$\bL P=(D_jK^k)_{kj}-A\overline A$ hold wherever $H>0$,
even when $\mu=0$. By a constant change of the strong basis,
we may assume that $H=I$ at $x_*$. Differentiating the
second identity in \eqref{transport} and using
$\mu=\dd\mu=0$ and $K=0$ at $x_*$, we obtain
$D_iK^j=-D_i\bD_j\mu$ there. Hence,
\[
    -\tr(\bL P)=\sum_i D_i\bD_i\mu+\tr(A\overline A)
    \geq0.
\]
Indeed, the first sum is nonnegative since $\mu$ attains
its minimum at $x_*$. Differentiating the orthogonality
equations, we see that $A$ is symmetric in this basis.
Thus, $\tr(A\overline A)=\sum_{i,j}|A_j^i|^2$. Finally,
$|\bL b_L|\leq C$ at $x_*$ in the original unitary
coordinates since $a=\bL a=0$ there. This proves the claim.

Since $\bL L|x|^2=1$ at $x_*$, taking $A_0>C$
contradicts the maximality of $Te^{A_0|x|^2}$ along
the holomorphic disc. Consequently,
\begin{equation}\label{oneout}
    \lambda_2=0\quad\text{on }W.
\end{equation}
\section{Estimates for the least Levi direction}\label{trace}

Suppose that $\|H^{-1}\|\leq N^C$. By \eqref{oneout},
the graph is strictly pseudoconvex on a ball of inverse
polynomial radius on which $H^{-1}$ is polynomially
bounded. By Lemma~\ref{control}, $g$ is polynomially
bounded there. On a smaller ball, we have
\begin{equation}\label{rough}
    |\dd\mu|\leq\poly\sqrt\mu,\qquad
    |g|+\sqrt\mu\,|\dd g|+|j_0|+|\dd j_0|\leq\poly.
\end{equation}
Indeed, since $\mu\geq0$ and its second derivatives
are polynomially bounded, $|\dd\sqrt\mu|\leq\poly$.
Thus, on segments of length $\sqrt{\mu(x)}$ through $x$,
we have $\mu\leq\poly\mu(x)$. Since $g=L\mu/\mu$ is
polynomially bounded, $|L\mu|\leq\poly\mu(x)$ on these
segments. Taking difference quotients at scale
$\sqrt{\mu(x)}$ and using the polynomial bounds for
the second derivatives of $L\mu$, we obtain
$|\dd(L\mu)(x)|\leq\poly\sqrt{\mu(x)}$.
If such a segment does not lie in the ball, then
$1/\sqrt{\mu(x)}$ is already polynomially bounded.
The quotient rule gives the desired estimate for
$\dd g$. The estimates for $j_0$ and $\dd j_0$ follow
from the polynomial bounds for $H^{-1}$.

\begin{lemma}\label{rapid}
On any sequence on which $H^{-1}$ is polynomially bounded
and $\mu=\rr$, we have $A=\rr$, $D_i\mu/\sqrt\mu=\rr$,
$D_iD_j\mu=\bD_jD_i\mu=\rr$, $K=\sqrt\mu\,\rr$,
$\bL P=\rr$ and $\bL(g+b_L)=\rr$.
\end{lemma}

\begin{proof}
We first show that $A=\rr$. Suppose first that $d\geq2$.
By a constant change of the strong basis with polynomial
bounds, we may assume that $H=I$ at the point under
consideration. For orthonormal vectors $e_1,e_2$, put
$u=e_1+\zeta e_2$ and $v=e_1-\zeta e_2$ with $|\zeta|=1$.
Since $u$ and $v$ are orthogonal, it follows from
\eqref{curv} that $R_{u\bar v u\bar v}=0$. Hence,
by \eqref{contract}, $|B(u,u)B(v,v)|\leq\mu\poly$.
The constant term of $B(u,u)B(v,v)$ in $\zeta$ is
$B(e_1,e_1)^2$. Taking the mean over $|\zeta|=1$
gives $|B(e_1,e_1)|^2\leq\mu\poly$. By polarization,
$B=\rr$ and hence $A=\rr$.

Suppose next that $d=1$. If $A\neq\rr$, there exists
a subsequence on which $|A|\geq N^{-C_0}$ for some
$C_0>0$. It follows from $\alpha=LA/A-P$ and
\eqref{mixedalpha} that $\alpha$ and $\beta$ have
polynomially bounded jets. Hence, by \eqref{transport},
$K$ is $\mu$ times a function with polynomially
bounded jets. Since $L\mu/\mu$ and $D_1\mu/\mu$
have the same jet bounds, all horizontal derivatives
of $K$ and $\mu$ are rapid. In particular, by
\eqref{tracealpha}, $\bL\alpha=5|A|^2+\rr$.
On the other hand, commuting the derivatives in
\eqref{Aeq}, we obtain
\[
\begin{aligned}
    \rr&=[\bL,L]A=(\bL\alpha+\bL P+L\overline P)A+\rr\\
       &=(\bL\alpha-2|A|^2)A+\rr=3|A|^2A+\rr,
\end{aligned}
\]
a contradiction. This proves that $A=\rr$.

We next show that $LA=\bL A=\rr$. Since
$|L\log\mu|\leq\poly$, $\mu$ remains comparable to
its initial value along sufficiently short flows
of $L+\bL$ and $i(L-\bL)$ of inverse polynomial
length. Hence, $A$ is uniformly rapid along these
flows. Taking difference quotients at times $N^{-m}$
for arbitrarily large fixed $m$ and using the polynomial
bounds for the second derivatives of $A$, we obtain
$LA=\bL A=\rr$. The same argument applies to any
rapid function with polynomially bounded second
derivatives.

We now show that
\begin{equation}\label{Qfirst}
    \sqrt\mu\,\bD_jQ=\rr.
\end{equation}
Indeed, by \eqref{rough} and the identity
$\bL\beta_i=D_i\overline g-
\sum_p\overline A_i^p\bD_p\log\mu+\bL b_i$,
we have $\sqrt\mu(|\beta_i|+|\bL\beta_i|)\leq\poly$.
Commuting $\bD_j$ and $\bL$ by using
$[\bD_j,\bL]=\sum_k\overline P_j^k\bD_k$ and applying
\eqref{mixedalpha}, we see that every term involving
$\beta_i$ or $\bL\beta_i$ contains a factor $A$ or
$\bL A$. Hence, $\sqrt\mu\,\bD_j\bL\alpha=\rr$. Applying
$\sqrt\mu\,\bD_j$ to \eqref{tracealpha}, we obtain
\eqref{Qfirst} since $\tr C$, $|A|^2$ and $\mathcal E$
have polynomially bounded first derivatives.

Put $\delta=\sqrt{\mu(x)}$. For $B_0>0$ sufficiently large,
let $y_*$ be a minimum point of
$\sqrt{\mu(y)}+\delta^{-1/2}|y-x|^2$ on
$\overline{B(x,N^{-B_0})}$. Comparing its value at $y_*$
with that at $x$, we have
$\sqrt{\mu(y_*)}+\delta^{-1/2}|y_*-x|^2\leq\delta$.
In particular, $|y_*-x|\leq\delta^{3/4}$. Since $\delta=\rr$,
$y_*$ is an interior point for $N$ sufficiently large. Thus,
$|\dd\sqrt\mu(y_*)|=2\delta^{-1/2}|y_*-x|\leq2\delta^{1/4}$.
Since $\eta_i=2D_i\sqrt\mu$ and $H^{-1}$ is polynomially
bounded, we obtain $Q(y_*)=\rr$.

Put $\sigma=\sqrt{\mu(y_*)}$ and denote by $\Phi_t$ the
local flow of $X$, where $X=\Rea D_j$ or $\Ima D_j$.
Take $\tau=\sigma N^{-B}$ with $B>0$ fixed and
sufficiently large. By \eqref{rough}, we have
$\sqrt\mu\approx\sigma$ along the flow for
$0\leq t\leq\tau$. Since $Q$ is real, it follows
from \eqref{Qfirst} that $Q=\rr$ along this flow.
Thus, $D_i\mu(y_*)=\sigma\rr$ and
$D_i\mu(\Phi_\tau(y_*))=\sigma\rr$. Taking the
difference quotient and using the polynomial bounds
for the second derivatives of $D_i\mu$, we obtain
$XD_i\mu(y_*)=\rr$. Consequently,
$D_iD_j\mu(y_*)=\bD_jD_i\mu(y_*)=\rr$.

Since $|y_*-x|\leq\delta^{3/4}$, the polynomial bounds
for the third derivatives of $\mu$ give
$D_iD_j\mu(x)=\bD_jD_i\mu(x)=\rr$. Moreover, since
$|\dd\mu(x)|=\rr$, the real Hessian of $\mu$ restricted
to the strong plane at $x$ is also rapid.
For any real unit vector $e$ in the strong plane at $x$
and any fixed $m>0$, Taylor's formula gives
\[
    0\leq\mu(x\pm N^m\delta e)
    =\delta^2\pm N^m\delta\,\dd\mu(x)[e]+\delta^2\rr.
\]
Hence, $N^m|\dd\mu(x)[e]|/\delta\leq1+\rr$.
Since $m>0$ is arbitrary, we obtain
$D_i\mu(x)/\sqrt{\mu(x)}=\rr$. In particular,
$\eta(x)=\rr$. The remaining assertions follow from
\eqref{transport}, \eqref{Aeq} and \eqref{tracealpha}.
\end{proof}
\subsection{A variation estimate}\label{radial}

Consider the flows constructed in Section~\ref{redone}.
Suppose that the flows exist on a disc of fixed radius
centered at $0$ on which $|a|\leq C$, $\|H^{-1}\|\leq N^C$
and $\sqrt\mu\approx\delta$, where $\delta>0$ and
$\delta=\rr$. Assume further that $r\leq1$ and
$r^{-1}\leq N^C$.

\begin{lemma}\label{vari}
Uniformly on the above discs, we have
$\partial_U x(t,U)=trL(x(t,U))+Y(t,U)$ with
$|Y|=\delta\rr$. Moreover, for $f=\log\mu,\log\det H$,
we have
\begin{equation}\label{discder}
    \partial_U(f\circ\Gamma)=r(Lf)\circ\Gamma+\rr,\qquad
    \partial_{\overline U}((Lf)\circ\Gamma)=O(r)+\rr,
\end{equation}
where the constant in $O(r)$ is independent of the
radius of the disc.
\end{lemma}

\begin{proof}
By \eqref{theta}, $\theta(Y)=O(r^2\delta^2)$.
Put $v=\dd z(Y)$, $v'=\dd\overline z(Y)$ and $b=rU$.
Then
\begin{align*}
    \dot v
    &=b(Pv+Av'+(T_0a)\theta(Y))-tr^2\overline U K,\\
    \dot v'
    &=\overline b(\overline P v'+\overline A v+
      (T_0\overline a)\theta(Y))+tr^2\overline U\overline K.
\end{align*}
Put $\mathcal E=v^tH\overline v+
(v')^t\overline H\overline{v'}$.
Differentiating $\mathcal E$ and using \eqref{transport}
and its conjugate, we see that the terms involving $P$
cancel. The terms involving $b_L$ are of order
$O(\mathcal E)$. By Lemma~\ref{rapid} and the polynomial
bounds for $H^{-1}$, the terms involving $A$ are of order
$\rr\mathcal E$, while the forcing terms are of order
$\delta\rr$. Hence,
$\dot{\mathcal E}\leq C\mathcal E+
\delta\rr\sqrt{\mathcal E}$.
Since $\mathcal E(0,U)=0$, we obtain
$\sqrt{\mathcal E}=\delta\rr$. Using again the polynomial
bounds for $H^{-1}$ and the estimate for $\theta(Y)$,
we obtain $|Y|=\delta\rr$.

Recall that $L\log\mu=g$ and $L\log\det H=j_0$.
By Lemma~\ref{rapid} and $|\bL b_L|\leq C$, we have
$|\bL g|+|\bL j_0|\leq C$, where $C$ is independent
of the radius of the disc. Moreover, by \eqref{rough},
$|\dd f|+|\dd(Lf)|\leq\delta^{-1}\poly$
for $f=\log\mu,\log\det H$. Hence,
$\dd f(Y)=\rr$ and $\dd(Lf)(\overline Y)=\rr$.
It follows from the chain rule and the first variation
estimate that \eqref{discder} holds.
\end{proof}

\section{An estimate for the Levi determinant}\label{maxima}

By \eqref{oneout}, we have $\lambda_2=0$ on $W$.
We shall show that there exist constants $c,a_0>0$
such that
\begin{equation}\label{power}
    D\geq c\lambda_2^{a_0}\quad\text{on }M_+.
\end{equation}

\subsection{Choice of a maximum point}

Multiplying the defining function by a positive constant,
we may assume that $D,T,\lambda_j\leq1$.
Put $u=1-\log D$ and $b=\log T$.
Suppose that \eqref{power} does not hold. Since
$\lambda_2^{n-1}\leq T\leq n\lambda_2$, there exists
a sequence of points $p\in M_+$ such that
$N:=u(p)\to\infty$ and $-b(p)=o(N)$.
Put $m=\sqrt{N(1-b(p))}$. Then $-b(p)=o(m)$ and $m=o(N)$.

On the set $\lambda_1\leq\lambda_2/2$ in $M_+$,
let $e$ be a local unit section of the eigenspace
corresponding to $\lambda_1$ and put
$\ell=[e]\in\mathbb{CP}^n$. Denote by $\partial\ell(e)$
the $(1,0)$ component of $\dd\ell(e)$, with norm taken
with respect to the Fubini--Study metric. Put
$R^2=1+|eu|^2+|eb|^2+|\partial\ell(e)|^2$.
Note that $R$ is independent of the choice of $e$
and satisfies $\log R\leq C-C_1b$.
Indeed, differentiating the eigenvector equation and
using $\lambda_1\leq\lambda_2/2$, we obtain
$|\dd\ell|\leq C/\lambda_2$. In the adapted unitary
coordinates at the point, where $a=0$ and $L=e$,
we have $\|H^{-1}\|\leq C/\lambda_2$.
It follows from \eqref{adj} and Lemma~\ref{control}
that $|eu|$ is bounded by a power of $1/T$.
The same is clearly true for $|eb|$.

For sufficiently small $\epsilon>0$ and sufficiently
large $\kappa>0$, consider the function
\[
    \mathcal F=\epsilon\log R+\varphi(b)+G(u)+\kappa|x|^2,
\]
where $\varphi(b)=b+me^{b/m}$ and $G(u)=-me^{-u/N}$.
Taking $\epsilon C_1<1/2$, we have
$\mathcal F\leq C_\kappa+b/2+m+G(u)$.
Since $T=0$ on $W$ by \eqref{oneout}, $\mathcal F$
attains its maximum on the set $\lambda_1\leq\lambda_2/2$
in $M_+$.

Let $x_*$ be a maximum point of $\mathcal F$.
Since $\lambda_1/\lambda_2\leq n^2D/T^2$,
$p$ belongs to the above set for sufficiently large $N$.
Moreover, $\mathcal F(x_*)\geq\mathcal F(p)
\geq(1-e^{-1})m-o(m)$. It follows that $b_*\geq-m$
and $u_*\geq N/2$ for sufficiently large $N$.
Put $r=R_*^{-1}\leq1$.

For $b\geq-2m$ and $u\geq N/4$, we have
$\lambda_1/\lambda_2\leq n^2e^{1-u-2b}
\leq n^2e^{1-N/4+4m}$.
Since $m=o(N)$, this quantity is of order $O(e^{-Cm})$
for every fixed $C>0$. In what follows, we apply the
estimates in Sections~\ref{graph}--\ref{trace}
with parameter $e^m$. Thus, polynomial bounds are
of order $e^{O(m)}$, and $\rr=O(e^{-Cm})$ for every
fixed $C>0$.

\subsection{Estimates along the least eigenline}

Take adapted unitary coordinates at $x_*$ so that $a_*=0$.
For a fixed $M_0>0$, consider the discs $\Gamma(U)$
constructed in Section~\ref{redone} at scale $r$, on
$|U|\leq s\leq M_0$, on which
\[
\begin{gathered}
    |x-x_*|+|a|\leq\rho,\qquad |\dd y(e)|\geq1/2,\\
    b\geq-2m,\qquad u\geq N/4,\qquad R\leq2R_*,
\end{gathered}
\]
where $\rho>0$ is fixed and sufficiently small.
We shall show that all these estimates can be improved.

Since $|\dd y(e)|\geq1/2$, every unit vector in
$\ker\dd y$ has distance at least $1/2$ from the least
eigenline. Hence,
\[
    \|H^{-1}\|\leq C/\lambda_2.
\]
In particular, $H^{-1}$ is polynomially bounded and,
by \eqref{adj}, $\mu=\rr$.

Put
\[
    \Lambda=\left(1,a,c_0+\sum_k a^kc_k\right),
    \qquad v=\log\mu,\qquad B=\log J_H.
\]
It follows from \eqref{adj} that
\begin{equation}\label{coarse}
\begin{aligned}
    u&=-v-B+f_1(x),\\
    b&=B+\log|\Lambda|^2+f_2(x)+\rr,
\end{aligned}
\end{equation}
where $f_1,f_2$ are uniformly smooth functions.
By \eqref{rough}, the error in the second identity
is rapid through first order.

We claim that, for $Z=(1,\tr P,\alpha,La)^t$,
\begin{equation}\label{normjet}
    R^2=Z^*\mathcal H(x,a)Z+\rr,\qquad
    cI\leq\mathcal H\leq CI,
\end{equation}
where $\mathcal H$ is smooth with uniform bounds
through second order.

Indeed, the component of $\Lambda$ orthogonal to $e$
is of the form $\mu V$, with $V$ and its first
derivatives polynomially bounded. This follows from
the identity
\[
    h(L,\overline X)=\mu\,\overline{\dd y(X)}
\]
and the polynomial bounds for the inverse of the
Levi operator on $e^\perp$ and its first derivatives.
It follows from \eqref{rough} that $\ell$ and $[\Lambda]$
agree up to rapid errors through first order.
Moreover, since $\mu|\dd u|=\rr$, we may replace $e$
by $L/|\Lambda|$, up to a phase factor, in the
definition of $R$ modulo rapid errors.

In the affine coordinates of $\mathbb{CP}^n$, the first
$d$ components of $L[\Lambda]$ are given by $La$,
and the remaining component is affine linear in $La$
with smooth coefficients in $(x,a)$. Since
$L\overline a=\overline K=\rr$, the same holds for
$L\log|\Lambda|^2$ modulo rapid errors.

Recall that
\[
    j_0=-\tr P-d b_L,\qquad g=\alpha-b_L.
\]
By \eqref{coarse}, we have
\[
\begin{aligned}
    Lb&=j_0+L\log|\Lambda|^2+Lf_2+\rr,\\
    Lu&=-g-j_0+Lf_1.
\end{aligned}
\]
By the above identities, $Lu$, $Lb$ and $L[\Lambda]$
are linear functions of $Z$ with smooth coefficients
modulo rapid errors. Conversely, $La$, $\tr P$ and
$\alpha$ can be recovered successively from
$L[\Lambda]$, $Lb$ and $Lu$ with uniform bounds.
This proves \eqref{normjet}.

\subsection{Mean value estimates}

By \eqref{normjet}, we have $r|Z|\leq C$. Integrating
along the radial segments, we obtain $|x-x_*|\leq Crs$
and $|v-v_*|+|B-B_*|\leq Cs$. In particular,
$\mu\approx_{M_0}\mu_*$. Since $r^{-1}\leq e^{O(m)}$,
Lemma~\ref{vari} applies.

Here and in what follows, we regard $x$ as the position vector in the ambient complex space $\C^{n+1}$.
We first note that $\partial_{\overline U}x=\rr$,
$\partial_{\overline U}a=\rr$ and
$\partial_{\overline U}Z=\rr$. Indeed, by
Lemma~\ref{rapid} and \eqref{rough}, we have
$\bL La=LK+[\bL,L]a=\rr$, where $LK=\rr$ follows
by applying the difference quotient argument in
the proof of Lemma~\ref{rapid} to $K$. Moreover,
\[
    \partial_{\overline U}(\alpha\circ\Gamma)
    =r(\bL\alpha)\circ\Gamma+\dd\alpha(\overline Y)
    =\rr,
\]
since $\delta|\dd\alpha|\leq e^{O(m)}$ and
$|Y|=\delta\rr$ by \eqref{rough} and Lemma~\ref{vari}.
The estimates for the remaining components follow
in the same way.

Denote by $\langle\cdot\rangle$ the mean over $|U|=s$.
By the Cauchy--Green formula, $x,a$ and $Z$ can be
approximated by holomorphic functions modulo rapid
errors. Since $y=rU$, we obtain
$\langle|x|^2-|x_*|^2\rangle\geq r^2s^2-\rr$.

We next show that
\[
    \langle\log R-\log R_*\rangle
    \geq-C(r^2s^2+\langle|a|^2\rangle)-\rr.
\]
Indeed, extending $\mathcal H$ smoothly in the ambient
coordinates, we can choose a holomorphic affine
matrix-valued function $Q$ in the variable
$\zeta=(x-x_*,a)$ such that
$\mathcal H=Q^*Q+O(|\zeta|^2)$. For this, it suffices
to take $Q(0)=\mathcal H_*^{1/2}$ and
$Q(0)^*\partial Q(0)=\partial\mathcal H(0)$.
By \eqref{normjet}, we have
$\log R=\log|QZ|+O(|\zeta|^2)+\rr$.
Since $|QZ|$ is bounded from below by a positive
constant, the desired estimate follows from the
submean value inequality applied to the holomorphic
approximation of $QZ$.

By \eqref{discder} and the Cauchy--Green formula,
the $U$-derivatives of $v$ and $B$ can be approximated
by holomorphic functions with errors of order
$O(r^2s)+\rr$.  
Indeed, for $f=v,B$, let $H_f$ be a holomorphic
primitive of the corresponding approximation to
$\partial_U f$, normalized by $H_f(0)=0$.
Since $f$ is real, through  radial integration we see that
$ 
f-f_*=2\Rea H_f+O(r^2s^2)+\mathfrak r.
$ 
Taking circle means, we obtain
 $|\langle v-v_*\rangle|
+|\langle B-B_*\rangle|\leq Cr^2s^2+\rr$.
By the  Taylor formula, we also have
$|\langle f_j(x)-f_j(x_*)\rangle|
\leq Cr^2s^2+\rr$ for $j=1,2$.
Since $|\Lambda_*|=1$ and $|\Lambda|^2\geq1+|a|^2$,
it follows from \eqref{coarse} that
\[
    |\langle u-u_*\rangle|\leq Cr^2s^2+\rr,\qquad
    \langle b-b_*\rangle
    \geq c\langle|a|^2\rangle-Cr^2s^2-\rr.
\]
Here the constants $c,C$ are independent of $M_0$.

Recall that $1\leq\varphi'\leq2$,
$\varphi''\geq e^{-2}/m$, $0<G'\leq m/N$ and
$|G''|\leq m/N^2$. Since $|u-u_*|\leq C_{M_0}$,
it follows from the above estimates and
$\langle\mathcal F-\mathcal F_*\rangle\leq0$,
by taking $\eps$ sufficiently small and then $\kappa$
sufficiently large, that
\begin{equation}\label{mean}
    r^2s^2+\langle|a|^2\rangle
    +\frac1m\langle(b-b_*)^2\rangle
    \leq C_{M_0}\frac{m}{N^2}+\rr=o(1/m).
\end{equation}

By \eqref{discder}, \eqref{coarse} and $r|Z|\leq C$,
the functions $a$ and $b$ are uniformly Lipschitz
in $U$. Hence, \eqref{mean} gives $a=o(1)$ and
$b-b_*=o(1)$ uniformly on the discs. Moreover,
$|x-x_*|\leq Crs=o(1)$ and thus $|\dd y(e)|=1+o(1)$.
Since $b_*\geq-m$, $u_*\geq N/2$ and
$|u-u_*|\leq C_{M_0}$, we have $b\geq-m-o(1)$
and $u\geq N/2-C_{M_0}$.
By the maximality of $\mathcal F$ and $G'\leq m/N$,
we obtain
\[
    \eps\log\frac{R}{R_*}
    \leq\varphi(b_*)-\varphi(b)+G(u_*)-G(u)
       +\kappa(|x_*|^2-|x|^2)=o(1).
\]
Consequently, $R/R_*\leq1+o(1)$. Thus, all the initial
estimates are improved. By continuous dependence
of the flows, the discs $\Gamma(U)$ extend to
$|U|\leq M_0$ for sufficiently large $N$.

Taking $s=1$ in \eqref{mean}, we have $r\to0$.
Since $M_0$ is arbitrary and $r|Z|\leq C$, it follows
from the Cauchy--Green formula and Montel's theorem
that, after passing to a subsequence, $rZ$ converges
locally uniformly to a bounded entire function,
which must be constant. Since $\partial_U a=rLa+\rr$
and $a=o(1)$, we obtain $rLa\to0$ in distributions
and hence locally uniformly. Similarly, by
\eqref{coarse}, $B-B_*=o(1)$. It follows from
\eqref{discder} that $r\tr P\to0$ locally uniformly.

In particular, by the identities in the preceding
subsection, we have $r\,eb\to0$ and
$r\,\partial\ell(e)\to0$ at the center.
Taking $e=L$ at the center, we also have
$r\,eu=-r\alpha+o(1)$. Since $rR_*=1$, the constant
limit $\omega$ of $r\alpha$ satisfies $|\omega|=1$.
By \eqref{discder} and $g=\alpha-b_L$, we obtain
$v\circ\Gamma-v_*\to2\Rea(\omega U)$, and hence
\[
    \frac{\mu\circ\Gamma}{\mu_*}
    \longrightarrow e^{2\Rea(\omega U)}
\]
locally uniformly.

Since $r^{-1}$ is polynomially bounded,
Lemmas~\ref{vari} and~\ref{rapid} give the remaining
hypotheses of Lemma~\ref{scale}. Thus, we obtain the model
\eqref{models}, which contradicts Lemma~\ref{obstruction}
and \eqref{volgap}. This proves \eqref{power}.

\section{The developing map at the edge of a spherical cap}\label{edge}

Recall that $\lambda_2=0$ on $W$ and $D\geq c\lambda_2^{a_0}$ on $M_+$ by
\eqref{oneout} and \eqref{power}, respectively. We shall show that
$W=\varnothing$ under the above assumptions. We follow the argument of
Hsiao, Huang, Li and Shao in Appendix~II of the December revision of
\cite{HHL26}, allowing points of infinite-type at the edge of the cap.

\subsection{A cap and its attached discs}
We first choose a smooth strictly plurisubharmonic function $P$ such that
$\max_W P=P(p)=0$ and $dP(p)|_{T_p^cM}\neq0$ for some $p\in W$. Let $p$
be a maximum point of $|x|^2$ on $W$ and put
$P(x)=|x|^2-|p|^2-\frac12|x-p|^2$. Then $p$ is the unique maximum point
of $P$ on $W$.

Suppose $dP(p)|_{T_p^cM}=0$. Let $L$ be a smooth real section of $T^cM$
such that $L(p)$ is a nonzero Levi null vector. Denote by $I$ the
standard complex structure. Since $[L,IL](p)\in T_p^cM$ and $\nabla_L
L+\nabla_{IL}(IL)=-I[L,IL]$, we have $L^2P(p)+(IL)^2P(p)=2|L(p)|^2>0$. We
may assume that $L^2P(p)>0$.

Extend $LP$ to a smooth function with compact support in the ambient
space and put $P_\tau=P+\tau LP$. For $\tau>0$ sufficiently small,
$P_\tau$ is strictly plurisubharmonic. Let $p_\tau$ be a maximum point of
$P_\tau$ on $W$. Then $p_\tau\to p$ as $\tau\to0$. Since $P(p_\tau)+\tau
LP(p_\tau)\geq P(p)\geq P(p_\tau)$, we have $LP(p_\tau)\geq0$. Hence,
$LP_\tau(p_\tau)=LP(p_\tau)+\tau L^2P(p_\tau)>0$ for small $\tau>0$.
Replacing $P$ and $p$ by $P_\tau-P_\tau(p_\tau)$ and $p_\tau$,
respectively, we obtain the desired $P$ and $p$.

Take local holomorphic coordinates $X=(z,w)$ centered at $p$ such that
$\rho(X)=u+\phi(z,s)$ is a defining function of $M$, where $w=u+is$ and
$d\phi(0)=0$. Put $d=-\rho(X)$, $q=X+de_w$ and $P_0(X)=P(q)$, where $e_w$
is the unit vector along the real $w$-axis. Denote by $\mathcal L_f$ the
complex Hessian of $f$.

Since the Levi corank at $0$ is at least two, there exists a nonzero Levi
null vector $V$ such that $\partial P(V)=0$. After a holomorphic change
of coordinates, we may assume that
\[
    \rho(\zeta V)=O(|\zeta|^3),\qquad
    P(\zeta V)=c|\zeta|^2+O(|\zeta|^3),\quad c>0.
\]
Indeed, since $\partial\rho$ and $\partial P$ are linearly independent at
$0$, the pure quadratic terms in both expansions can be eliminated by a
holomorphic change of coordinates of the form $X\longmapsto X+B\ell(X)^2,
\ell(V)=1$. The above estimates remain valid upon taking a defining
function of the graph form. By the min--max principle, the eigenvalues of
the Levi form before and after these changes are comparable. In what
follows, $D$ and $\lambda_j$ are computed with respect to the new
defining function $\rho$ and an orthonormal tangent frame.

Since $dP(0)|_{T_0^cM}\neq0$, we may take $P$ as one of the local
coordinates on $M$ and choose a neighborhood $U$ of $0$ in $M$ such that
$U^+=\{q\in U:P(q)>0\}$ is simply connected. Every point of $U^+$ is
strongly pseudoconvex and hence spherical. By the Poincar\'e--Alexander
theorem, the transition maps are restrictions of automorphisms of the
unit ball. Since $U^+$ is simply connected, we obtain a local CR
diffeomorphism of $U^+$ into the unit sphere. Denote by $F$
its one-sided holomorphic extension into $\B^{n+1}$ and put
$J=\det F'$. On $U^+$, we have
\begin{equation}\label{edgefactor}
    |F|=1,\qquad \partial |F|^2=a\,\partial\rho,\qquad
    |J|^2=a^{n+2}|\partial\rho|^2D,\quad a>0.
\end{equation}
To see the last identity, let $e_1,\ldots,e_n$ be an orthonormal
basis of $T_q^{1,0}M$ and $\nu$ the unit complex normal at $q\in U^+$.
By the second identity, the Gram matrix of $F'e_1,\ldots,F'e_n$
is $a$ times the Levi matrix of $\rho$ in this basis. Since
$|\langle F'\nu,F\rangle|=a|\partial\rho|$, we obtain that
$|J|^2=a^nD\cdot a^2|\partial\rho|^2$.

We next give a lower bound for $a$ which will be used to estimate a primitive of $J^{-\alpha}$.

\begin{lemma}\label{wedge}
For each $C>0$, there exists $d_0>0$ such that $F$ extends
holomorphically to $\{0<d<d_0,\ P_0>-Cd\}$ near $0$. Moreover,
$|F|<1$ and $J\neq0$ there, and $a\geq c_0>0$ on $U^+$ near $0$.
\end{lemma}

\begin{proof}
Extend $V$ smoothly to a complex tangential vector field $V_q=(v_q,*)$ on
$M$ such that $\partial P(V_q)=0$. Consider the attached analytic discs
$A(\zeta)=(z+r\zeta v_q,w_{q,r}(\zeta))$ with
$\operatorname{Im}w_{q,r}(0)=s$. They are obtained by solving the Bishop
equation
\[
    U+\phi(z+r\zeta v_q,s+\mathcal T U)=0,\qquad
    w_{q,r}=U+i(s+\mathcal T U),
\]
where $\mathcal T$ is the harmonic conjugation operator with mean zero.
The implicit function theorem in $C^{2,\alpha}$ applies since the
linearization at the origin is the identity. For $r=0$, $A\equiv q$ and
its first variation is $\zeta V_q$. By the normalization of $\rho$, its
second variation vanishes at $q=0$. It follows that, for some $\gamma>0$,
\[
    P(A(\zeta))\geq P(q)+2\gamma r^2,\quad |\zeta|=1,
    \qquad A(0)=q-b(q,r)e_w,
\]
where $b(q,r)=o(r^2)$ as $(q,r)\to(0,0)$. In what follows, we take $r>0$
with $P(q)>-\gamma r^2$, so that $A(\partial\Delta)$ is contained in the
cap.

We claim that $b_r>0$. Put $U_*=\rho\circ A$. Since the level
hypersurfaces of $\rho$ are pseudoconvex, decomposing $A'$ into a complex
tangential vector to the level hypersurface and $(U_{*,\zeta}/\rho_w)e_w$
gives $\Delta U_*\geq-C'|\nabla U_*|$. Since $U_*=0$ on $\partial\Delta$
and $A$ is nonconstant, $U_*\not\equiv0$ by the strong pseudoconvexity
along $A(\partial\Delta)$. By the strong maximum principle and the Hopf
lemma, $U_*<0$ in $\Delta$ and $\partial U_*/\partial|\zeta|>0$ on
$\partial\Delta$.

Write $\partial_r A-\zeta A'/r=Be_w$, where $B$ is holomorphic with
$B(0)=-b_r\in\mathbb R$. Differentiating $\rho\circ A=0$ on
$\partial\Delta$, we obtain
\[
    2\operatorname{Re}(\rho_w(A)B)
    =-\frac1r\frac{\partial U_*}{\partial|\zeta|}<0.
\]
Let $E$ be a nonvanishing holomorphic function on $\Delta$ such that the
imaginary part of $\log E$ is the harmonic extension of $\arg\rho_w(A)$
on $\partial\Delta$. Since $\rho_w$ is close to $1/2$, we have
$\operatorname{Re}E(0)>0$ and $\operatorname{Re}(EB)<0$ on
$\partial\Delta$. It follows from the mean value property that $b_r>0$.

At the lower endpoint $r^2=(-P(q))_+/\gamma$, we have
$b(q,r)\leq(-P(q))_+/C$ after shrinking the neighborhood of $0$. On the
other hand, for a fixed sufficiently small upper radius $r_0>0$,
$b(0,r_0)>0$ and hence $b(q,r_0)>d_0>0$ for $q$ near $0$. Consequently,
the centers of the discs give smooth coordinates on the set $0<d<d_0$,
$P_0>-Cd$.

Let $f$ be a component of $F$ or $1/J$. We claim that all the negative
Fourier coefficients of $f\circ A$ vanish on $\partial\Delta$. The same
holds for all holomorphic derivatives of $f$.

Indeed, keeping $r$ fixed, move $q$ into $U^+$ along a curve on which $P$
increases and then decrease $r$ to zero. Translating this compact family
of discs by $-\varepsilon e_w$ for small $\varepsilon>0$, we may assume
that their boundaries lie in the one-sided neighborhood where $F$ and
$1/J$ are holomorphic. The assertion holds for the constant disc. The set
of parameters for which it holds simultaneously for $f$ and all its
derivatives is closed by continuity. It is also open. Indeed, the Taylor
expansions of $f$ and its derivatives about the points of a given circle
have a common positive radius of convergence, and the difference of two
discs is holomorphic in $\zeta$. The assertion now follows by letting
$\varepsilon\rightarrow0$.

Denote by $\langle\cdot\rangle$ the mean over $\partial\Delta$. Put
$\widetilde f(A(0))=\langle f\circ A\rangle$. Since the negative Fourier
coefficients vanish, taking means preserves products. Thus,, for any real
parameter $\sigma$ of the discs,
\[
 \partial_\sigma\widetilde f(A(0))
 =\langle(f'\circ A)\partial_\sigma A\rangle
 =\langle f'\circ A\rangle\,\partial_\sigma A(0).
\]
Since the centers give coordinates, $\widetilde f$ is holomorphic and
$\widetilde f'=\langle f'\circ A\rangle$. For sufficiently small discs
centered over $U^+$, the extension agrees with $f$ by the mean value
property. Applying the above identities to $J(1/J)=1$, we see that the
extended map has nonvanishing Jacobian. Its values lie in the closed unit
ball and hence in the open unit ball by local invertibility. The
extensions agree by uniqueness.

It remains to show that $a$ is bounded from below by a positive constant.
Since $\partial P$ and $\partial\rho$ are linearly independent, we may
choose a real vector $v\in T_qM$ depending smoothly on $q$ such that
$dP(v)=0$ and $d\rho(iv)=-1$. For $q\in U^+$, consider $q+\zeta v$ with
$|\zeta-it|<t$, where $t>0$ is fixed and sufficiently small. Since
$|\zeta|^2\leq2t\operatorname{Im}\zeta$, we have
$d\approx\operatorname{Im}\zeta$ and $P_0\geq-C'd$ on these discs. Taking
$C>C'$, we see that $1-|F(q+\zeta v)|^2$ is superharmonic there and has a
uniform positive lower bound on $|\zeta-it|\leq t/2$ by compactness.
Comparing it with the radial harmonic function on $t/2<|\zeta-it|<t$
having this lower bound on the inner circle and zero on the outer circle,
we obtain $a(q)\geq c_0>0$, since the inward normal derivative at
$\zeta=0$ is $a(q)$ by \eqref{edgefactor}.
\end{proof}

\subsection{An estimate for the Jacobian}

For each fixed $L>0$, we claim that near $0$,
\begin{equation}\label{neededjac}
 |J|^{-1}\leq C_Ld^{-m}\quad\text{for } d>0,\quad P_0\geq-Ld.
\end{equation}

Take $0<\alpha<2/a_0$ and $\epsilon>0$ such that $\epsilon(2+L)<1/2$.
Apply Lemma~\ref{wedge} with $C>1/\epsilon$. Since the wedge over a small
$(z,s)$-box is contractible and $J\neq0$, we may choose a holomorphic
branch of $J^{-\alpha}$. Shrinking the box, we may assume that the
$w$-fibers are simply connected and contain a common point $w_0$.
Integrating $J^{-\alpha}$ from $w_0$ to $w$ in each fiber, we obtain a
holomorphic function $G$ with $G_w=J^{-\alpha}$. Clearly, $G$ is smooth
up to $U^+$.

For $q_0\in M$ near $0$, put $Y(X)=P(X)-\eta|X-q_0|^2$ and $Y_0(X)=Y(q)$,
where $\eta>0$ is chosen so that $Y$ is strictly plurisubharmonic. Fix
$r>0$ and $0<d_*<d_0$ sufficiently small. For small $t>0$, let $X$ be a
maximum point of $\operatorname{Re}G+AY$ on
\[
 |q-q_0|\leq r,\qquad \epsilon(t-Y_0)_+\leq d\leq d_*.
\]
Here, $A>0$ will be chosen later. Since $P_0\geq Y_0\geq t-d/\epsilon$,
this set lies in the union of the wedge and $U^+$. On $|q-q_0|=r$, we
have $P_0\geq t-d/\epsilon+\eta r^2$. Thus, $\operatorname{Re}G+AY$ is
uniformly bounded from above on the upper and lateral boundaries by
compactness. By strict plurisubharmonicity, $X$ cannot be an interior
point.

Suppose that $X$ is on the lower boundary away from the upper and lateral
boundaries. Choose a unit complex tangential vector $V$ at $q$ in the
span of the two eigenvectors of the Levi form corresponding to
$\lambda_1(q)$ and $\lambda_2(q)$ such that $\partial Y(V)=0$. Put
$h=\mathcal L_\rho(V)\leq\lambda_2(q)$. Identifying $V$ with its
translate at $X=q-de_w$, we have $\partial Y_0(V)=0$ and $\mathcal
L_{Y_0}(V) =\mathcal L_Y(V)|_q-Y_u(q)h\geq c>0$ near $0$, since
$\lambda_2(0)=0$.

First, suppose that $d>0$. The lower boundary is locally defined by
$\rho+\epsilon(t-Y_0)=0$, and $V$ is complex tangential to this
hypersurface. After shrinking the neighborhood of $0$, we have
\[
    \mathcal L_{\rho+\epsilon(t-Y_0)}(V)
    =h-\epsilon\mathcal L_{Y_0}(V)<0.
\]
Eliminating the pure quadratic term in the direction of $V$, we obtain a
holomorphic parabola tangent to $V$ and lying in the interior except at
$X$. This contradicts the maximum principle.

Next, suppose that $d=0$. Then $Y(q)\geq t$. Since $\partial\rho$ and
$\partial Y$ are linearly independent near $0$, there exists a
holomorphic parabola $B(\zeta)=q+\zeta V+\zeta^2B_2$ such that
\[
\begin{aligned}
    \rho(B(\zeta))
    &=h|\zeta|^2+O(|\zeta|^3),\\
    Y(B(\zeta))
    &=Y(q)+\mathcal L_Y(V)|_q|\zeta|^2+O(|\zeta|^3).
\end{aligned}
\]
Put $Q(\zeta)=B(\zeta)-\rho(B(\zeta))e_w$. Then $Q(\zeta)\in M$ and
$Y(Q(\zeta)) =Y(q)+\mathcal L_{Y_0}(V)|\zeta|^2+O(|\zeta|^3)$. In
particular, $Q(\zeta)$ remains on the lower boundary for sufficiently
small $|\zeta|$.

Since $Q_{\bar\zeta}(0)=0$ and $Q_{\zeta\bar\zeta}(0)=-he_w$, it follows
from \eqref{edgefactor}, Lemma~\ref{wedge} and \eqref{power} that
\[
\begin{aligned}
 \partial_\zeta\partial_{\bar\zeta}
 ((\operatorname{Re}G+AY)\circ Q)(0)
 &=A\mathcal L_{Y_0}(V)-h\operatorname{Re}G_w(q)\\
 &\geq Ac-h|G_w(q)|\geq Ac-C\lambda_2(q)^{1-a_0\alpha/2}>0
\end{aligned}
\]
for $A$ sufficiently large. This contradicts the choice of $X$ also when
$Y(q)=t$.

Thus, the maximum is attained on the upper or lateral boundary. If
$P(q_0)\geq-(L+1)t$, then $\epsilon(t-P(q_0))_+\leq\epsilon(L+2)t<t$.
Applying the same argument to $-G$ and $\pm iG$, we obtain a uniform
bound for $|G(q_0-te_w)|$. Hence, $G$ is bounded on $\{d>0,\
P_0\geq-(L+1)d\}$ near $0$.

For $d(X)>0$ and $P_0(X)\geq-Ld(X)$, we have $B(X,c_Ld(X))\subset\{d>0,\
P_0>-(L+1)d\}$ for some uniform $c_L>0$. By the Cauchy estimate,
$|J(X)|^{-\alpha}=|G_w(X)|\leq C_L/d(X)$. This proves \eqref{neededjac}
with $m=1/\alpha$.

\subsection{Smoothness of $F$ up to the corner}

Fix $L>0$. We shall show that $F$ is smooth up to the corner of
$\{d\geq0,\ P\geq-Ld\}$ near $0$. Since $\partial\rho$ and $\partial P$ are linearly independent near $0$,
we may choose $v_q\in T_qM$ depending smoothly on $q$ such that
$dP(v_q)=0$, $d\rho(iv_q)=-1$ and $dP(iv_q)<-L-1$. Taking $P$ as one of
the local coordinates on $M$, we obtain a smooth family of real curves
$\gamma_q$ in $M$ with $\gamma_q(0)=q$, $\gamma_q'(0)=v_q$ and
$P(\gamma_q(x))=P(q)+x^2$.

On a sufficiently small rectangle in the $\zeta=x+i\tau$ plane, let
$Z(q,\zeta)$ and $R(q,\zeta)$ be almost holomorphic extensions of
$\gamma_q(x)$ and $\partial\rho(\gamma_q(x))$, respectively, depending
smoothly on $q$. Thus, along the real axis,
\[
    \partial_\tau^j Z=i^j\partial_x^j Z,\qquad
    \partial_\tau^j R=i^j\partial_x^j R
    \quad\text{for all }j\geq0.
\]
For $P(q)>0$ and $\tau>0$, we have $d(Z)\approx\tau, P_0(Z)\geq-C\tau$. Thus,
\eqref{neededjac} holds on $B(Z,c\tau)$ for some $c>0$ independent
of $q$ and $\zeta$, when $L$ in \eqref{neededjac} is taken
sufficiently large. Since $|F|<1$ and $(F')^{-1}=(\adj F')/J$,
it follows from the Cauchy estimates that $(F')^{-1}$ and all
its holomorphic derivatives at $Z$ are bounded by powers of
$\tau^{-1}$.

Put $U=F(Z)$, $H=R(F'(Z))^{-1}$, $g=HU$ and $V=gU$.
Since $\partial_{\bar\zeta}Z$ and $\partial_{\bar\zeta}R$
vanish to infinite order on the real axis, the chain rule gives
$\partial_{\bar\zeta}(U,H,g,V)=O(\tau^N)$ for every $N>0$,
uniformly for $q$ near the origin. The same estimate holds for all derivatives
of $\partial_{\bar\zeta}(U,H,g,V)$ with respect to $q$, $x$
and $\tau$.

For $\tau=0$, it follows from \eqref{edgefactor} that
$\overline U^{\,t}F'(Z)=aR$. Hence, $H=\overline U^{\,t}/a$.
Since $|U|=1$, we have $g=HU=1/a$ and $H=\overline V^{\,t}$.
For $\tau<0$, put
\[
    (H,g,V)(q,\zeta)=\big(
    \overline{V(q,\bar\zeta)}^{\,t},
    \overline{g(q,\bar\zeta)},
    \overline{H(q,\bar\zeta)}^{\,t}\big).
\]

For $P(q)>0$, the two boundary values agree on the real axis.
Since $\partial_{\bar\zeta}(H,g,V)$ vanishes to infinite order
there on both sides, we have
$\partial_\tau^j(H,g,V)=i^j\partial_x^j(H,g,V)$ at $\tau=0$
from either side for every $j\geq0$. Thus, $(H,g,V)$ is smooth
across the real axis. Moreover, by the above estimates,
$\partial_{\bar\zeta}(H,g,V)$ is uniformly bounded in every
$C^k$-norm as $P(q)\rightarrow 0$.

On the vertical sides of the rectangle,
$P(\gamma_q(x))=P(q)+x^2\geq x^2$ is bounded away from zero.
Hence, by the smoothness of $F$ up to $U^+$ and the interior
estimates, all derivatives of $(H,g,V)$ with respect to $q$
are uniformly bounded on these sides. On
the horizontal sides, this follows directly from interior estimates.
Applying the Cauchy--Green formula and using the above estimates for the
$\overline\partial$-derivatives, we obtain uniform bounds for all
derivatives of $(H,g,V)$ on a smaller rectangle. Hence, $(H,g,V)$ extends
smoothly to $P(q)\geq0$.

We claim that $g(0,0)>0$. Otherwise, since $g(0,x)\geq0$, we have
$|H(0,x)|=g(0,x)=O(x^2)$. By almost holomorphicity,
$H(0,i\tau)=O(\tau^2)$. On the other hand, the Cauchy estimate gives
$F'(Z(0,i\tau))=O(\tau^{-1})$. Hence,
$R(0,i\tau)=H(0,i\tau)F'(Z(0,i\tau))=O(\tau)$, contradicting
$R(0,0)=\partial\rho(0)\neq0$. Thus, $U=V/g$ is smooth up to $P(q)=0$ and
$a=1/g$ extends smoothly to the corner on $M$ with $a(0)>0$.

Since $Z(q,0)=q$, $\partial_\tau Z(q,i\tau)|_{\tau=0}=iv_q$ and
$d\rho(iv_q)=-1$, the map $(q,\tau)\mapsto Z(q,i\tau)$ is a local
diffeomorphism near $(0,0)$. By the choice of $v_q$, we have
$P(Z(q,i\tau))\leq P(q)-Ld(Z(q,i\tau))$ for small $\tau\geq0$. Thus, the
inverse image of $\{d\geq0,\ P\geq-Ld\}$ lies in $\{P(q)\geq0,\
\tau\geq0\}$, which proves the assertion.

\subsection{Completion of the proof of Theorem~\ref{reduction}}

By \eqref{edgefactor}, we have $J(0)=0$. For sufficiently small $b>0$,
put
\[
    \mathcal S_h=\{X:|X|\leq b,\ P_0\geq0,\ |\rho|\leq h\},
    \qquad Q=P-\eta|X|^2,
\]
where $\eta>0$ is sufficiently small so that $Q$ is strictly
plurisubharmonic.

We will apply Section~8.3 with $L>\sup |P_u|$ near the origin. Since $P_0$ is invariant under translation along the real $w$-axis, we have
$P(X)\ge P_0(X)-Ld(X)\ge-Ld(X)$
whenever $P_0(X)\ge0$ and $d(X)\ge0$.
Take an integer $N>2m+2$. For $h>0$ sufficiently small, consider the
holomorphic map
\[
    \widetilde F_h(X)
    =\sum_{j=0}^{N}\frac{(2h)^j}{j!}
      \frac{\partial^j F}{\partial w^j}(X-2he_w)
\]
defined in a neighborhood of $\mathcal S_h$. Let $F_h=\widetilde
F_h+T_N(F-\widetilde F_h)$, where $T_N(F-\widetilde F_h)$ denotes the
holomorphic Taylor polynomial of order $N$ at $0$. By Taylor's formula and the smoothness of $F$ up to the corner, we have
$\|\widetilde F_h-F\|_{C^{N+1}}=O(h^{N+1})$ on $\mathcal
S_h\cap\{\rho\leq0\}$, and the coefficients of $T_N(F-\widetilde F_h)$
are of order $O(h^{N+1})$. Since all derivatives of $F_h-F$ of order
at most $N$ vanish at $0$, applying Taylor's formula in local
real coordinates with $P_0$ and $d$ as the first two coordinates,
we obtain $|F_h-F|+|F_h'-F'|\leq Ch^{N+1}|X|^N$ on
$\mathcal S_h\cap\{\rho\leq0\}$.

Put $\Phi_h=|F_h|^2-1$. By \eqref{edgefactor}, we have
$\partial_u|F|^2(0)=a(0)>0$. It follows from the construction
of $F_h$ that $|F_h'|\leq C$ and $\partial_u\Phi_h\geq c>0$
on $\mathcal S_h$ for $b$ and $h$ sufficiently small. Fix a sufficiently small constant $c_*>0$ and put
$R_h=\Phi_h-c_*hQ$. Let $X_h$ be a minimum point of $R_h$ on
$\mathcal S_h\cap\{\det F_h'=0\}$. Since $\det F_h'(0)=J(0)=0$,
we have $R_h(X_h)\leq R_h(0)=0$.

For any critical point $X$ of $F_h$ in $\mathcal S_h\cap\{\rho<0\}$, it
follows from \eqref{neededjac} and the above approximation that
$(-\rho)^m\leq C|J(X)| \leq Ch^{N+1}|X|^N$. Since $N>2m+2$, we obtain
$\rho\geq-Ch^2|X|^2$ at every critical point of $F_h$ in $\mathcal S_h$.

On $M\cap\{P\geq0\}$ near $0$, we have $|\Phi_h(q)|\leq Ch^{N+1}|q|^N$. Here we establish the preceding local estimates first
on $|X|\le 2b$, therefore they apply along the entire
segment joining $q$ to $X$ whenever $X\in S_h$.
Integrating $\partial\Phi_h/\partial u$ from $q$ to $X$, we obtain
$\Phi_h(X)\geq c\rho_+-C'h^2|X|^2$ at every critical point $X$ of $F_h$
in $\mathcal S_h$. It follows that $R_h>0$ at critical points on $\rho=h$ for sufficiently
small $c_*$. On $P_0=0$, we have $Q\leq C|\rho|-\eta|X|^2$. Hence, at
critical points on $P_0=0$, $R_h\geq(c-Cc_*h)\rho_+ +(c_*\eta
h-C_1h^2)|X|^2>0$ except at $0$, provided $h$ is sufficiently small.
Moreover, $F_h$ has no critical points on $\rho=-h$.

On $|X|=b$, the part with $P_0\geq\eta b^2/4$ contains no critical points
of $F_h$ for sufficiently small $h$, by compactness on $U^+$. On the
remaining part, we have $Q\leq-\frac{\eta b^2}{2}$, and hence $R_h>0$ at
critical points there. Consequently, either $X_h$ is an interior point of $\mathcal S_h$ or
$X_h=0$.

Suppose first that $X_h$ is an interior point. Take a unit vector
$U\in\ker F_h'(X_h)$. Since
\[
    \partial R_h(U)=-c_*h\partial Q(U)=O(h),
    \qquad \frac{\partial R_h}{\partial u}\geq\frac c2,
\]
we can choose a vector $V=U+O(h)e_w$ such that $\partial R_h(V)=0$. Then
$\mathcal L_{R_h}(V) =|F_h'V|^2-c_*h\mathcal L_Q(V)<0$ for sufficiently
small $h$.

Suppose next that $X_h=0$. Let $V$ be the nonzero Levi null vector at $0$
chosen above with $\partial P(V)=0$. By the Levi form identity and the
construction of $F_h$, we have $F_h'(0)V=F'(0)V=0$. It follows that
\[
    \partial R_h(V)=0,\qquad
    \mathcal L_{R_h}(V)
    =-c_*h\mathcal L_Q(V)<0.
\]
Moreover, $\mathcal L_{P_0}(V)=\mathcal L_P(V)>0$. Since
\[
\begin{aligned}
    \partial R_h(0)
    &=a(0)\partial\rho(0)-c_*h\partial P(0),\\
    \partial P_0(0)
    &=\partial P(0)-P_u(0)\partial\rho(0),
\end{aligned}
\]
$\partial R_h(0)$ and $\partial P_0(0)$ are linearly independent for
sufficiently small $h$.

In either case, choose $B$ so that for $A(\zeta)=X_h+\zeta V+\zeta^2B$ we
have $R_h(A(\zeta))=R_h(X_h)+\mathcal L_{R_h}(V)|\zeta|^2+O(|\zeta|^3)$.
When $X_h=0$, we may choose $B$ so that in addition
$P_0(A(\zeta))=\mathcal L_{P_0}(V)|\zeta|^2+O(|\zeta|^3)$. Thus,
$A(\zeta)\in\operatorname{Int}(\mathcal S_h)$ and
$R_h(A(\zeta))<R_h(X_h)$ for $0<|\zeta|\leq\delta$, where $\delta>0$ is
sufficiently small. By the minimality of $R_h(X_h)$ on the critical set,
$\det F_h'\circ A$ has an isolated zero at $0$.

Take a constant real vector $\xi$ such that $dR_h(\xi)<0$ at $X_h$ and,
if $X_h=0$, $dP_0(\xi)>0$. Shrinking $\delta$ if necessary, we have
$A_\epsilon(\zeta):=A(\zeta)+\epsilon\xi\in\operatorname{Int}(\mathcal
S_h)$ and $R_h(A_\epsilon(\zeta))<R_h(X_h)$ for $|\zeta|\leq\delta$ and
all sufficiently small $\epsilon>0$. By Rouch\'e's theorem, $\det
F_h'\circ A_\epsilon$ has a zero in $|\zeta|<\delta$, contradicting the
choice of $X_h$.

We have thus excluded the case where $W\neq\varnothing$ and every point
of $W_1$ is of infinite regular type, including the case
$W_1=\varnothing$. Hence, if $W\neq\varnothing$, there exists a point of
$W_1$ of finite regular type. By Lemma~\ref{average} and the corank-one
criterion, this point is $h$-extendible. This completes the proof of
Theorem~\ref{reduction}.
\hfill$\square$

\end{document}